\documentclass[a4paper,11pt]{article}

\usepackage[small,bf,hang]{caption} 

\usepackage[ruled,linesnumbered]{algorithm2e}
\usepackage{amsmath,amsthm,amssymb}
\usepackage{graphicx,subcaption,tikz}
\usepackage{comment,xspace,paralist}							
\usepackage[shortlabels]{enumitem}
\setlist[itemize]{itemsep=2pt,parsep=0pt,topsep=4pt,partopsep=0pt}
\setlist[enumerate]{label=\upshape(\alph*),itemsep=2pt,parsep=0pt,topsep=4pt,partopsep=0pt}	
\usepackage{hyperref}
\usepackage{changepage}
\hypersetup{
    colorlinks=true,
    citecolor = blue,
    linkcolor=blue,
    filecolor=magenta,
    urlcolor=cyan,
}
\usepackage[margin=1in]{geometry}
\usepackage{verbatim}
\usepackage[capitalize]{cleveref}
\usepackage{color}
\usepackage{authblk}

\usetikzlibrary{decorations.pathreplacing, calligraphy}

\definecolor{ptInk}{HTML}{1D2A36}
\definecolor{ptTeal}{HTML}{14665F}
\definecolor{ptSlate}{HTML}{385B80}
\definecolor{ptRust}{HTML}{88451F}
\tikzset{
    pt diagram/.style={
        x=.07\linewidth, y=1cm, font=\small, text=ptInk,
        line cap=round, line join=round, inner sep=1.2pt
    },
    pt set/.style={draw=ptTeal, fill=ptTeal!5, line width=.62pt},
    pt dashed/.style={draw=ptSlate, dash pattern=on 3pt off 2pt, line width=.7pt},
    pt inner/.style={draw=ptTeal, fill=ptTeal!12, line width=.55pt},
    pt edge/.style={draw=ptInk, line width=.85pt},
    pt vertex/.style={circle, fill=ptInk, inner sep=0pt, minimum size=4.6pt},
    pt top/.style={draw=ptRust, line width=.58pt, rounded corners=1.8pt},
    pt bottom/.style={draw=ptSlate, line width=.58pt, rounded corners=1.8pt},
    pt block/.style={draw=ptInk, line width=.55pt, rounded corners=2.2pt}
}

\newtheorem{theorem}{Theorem}[section]
\newtheorem{lemma}[theorem]{Lemma}

\Crefname{claim}{Claim}{Claims}

\Crefname{subsection}{Subsection}{Subsections}

\Crefname{conjecture}{Conjecture}{Conjectures}
\theoremstyle{definition}

\expandafter\let\expandafter\oldproof\csname\string\proof\endcsname
\let\oldendproof\endproof
\renewenvironment{proof}[1][\proofname]{%
	\oldproof[\normalfont\bfseries #1]%
}{\oldendproof}

\newcommand{\arxiv}[1]{\href{https://arxiv.org/abs/#1}{\texttt{arXiv:#1}}}

\usepackage{libertinus}

    \title{Polynomial $\chi$-boundedness of $P_7$-free graphs}

    \author[1]{Shenwei Huang}
    
    \author[2]{Yidong Zhou}

	\affil[1] {School of Mathematical Sciences and LPMC, Nankai University, Tianjin 300071, P.R.~China. Email: {\tt shenweihuang@nankai.edu.cn}.}

    \affil[2] {College of Computer Science, Nankai University, Tianjin 300350, China.}

\begin{document}

\maketitle

\begin{abstract}
    We prove that the chromatic number of a graph with no induced path on seven vertices is bounded by a fixed power of its clique number.

\medskip

\end{abstract}

\section{Introduction}
    All graphs are finite and simple, and $P_t$ is the path on $t$ vertices.
    A graph is $P_t$-free if it contains no induced $P_t$.
    For a vertex set $A$ in a graph $G$ write $\chi(A)=\chi(G[A])$ and $\omega(A)=\omega(G[A])$, with both values zero for the empty set.
    We use the same convention for induced subgraphs of other graphs.
    We identify a component with its vertex set.
    A connected set is a nonempty set inducing a connected graph.
    Write $N_G(A)$ for the vertices outside $A$ with a neighbor in $A$ and $N_G(x)$ for the open neighborhood of $x$.
    The subscript is omitted when the graph is fixed.

    A vertex \emph{sees} another vertex if the two are adjacent.
    A vertex \emph{meets} a set if it has a neighbor in the set, and \emph{misses} the set otherwise.
    Two disjoint sets are \emph{complete} to each other if every possible edge between them is present, and \emph{anticomplete} if no such edge is present.
    A vertex outside a set is complete or anticomplete to the set if it sees all or none of its vertices, respectively, and is mixed on it otherwise.
    For a vertex $v$ outside $X$, an induced $P_r$ \emph{from $v$ into $X$} is an induced path on $r$ vertices starting at $v$ with all its other vertices in $X$.
    A \emph{module} of a graph is a nonempty vertex set to which every vertex outside the set in that graph is complete or anticomplete.
    Write $[n]=\{1,\ldots,n\}$.

    Let $d$ be any integer at least $15$ such that every nonempty $P_7$-free graph on $N$ vertices has a clique or a stable set of size at least $N^{2/d}$.
    Such an integer exists by the Erd\H{o}s--Hajnal property of paths, proved independently by Huang, Zhou and Zhou~\cite[Theorem~1.1]{HZZ-EH} and by Nguyen~\cite[Theorem~1.2]{Nguyen}.
    A team at Google Research and Google DeepMind has also reported an independent proof of this result in a \href{https://github.com/google-deepmind/superhuman/blob/main/FutureMath/Erdos-Hajnal/Erdos_Hajnal.pdf}{manuscript posted on GitHub}.
    Put $b=689d$, $D=10^6b$ and $\ell=1000b$.

    \begin{theorem}\label{th:main}
        Every $P_7$-free graph $G$ satisfies $\chi(G)\le\omega(G)^{D+2\ell}$.
    \end{theorem}

    The exponent in Theorem~\ref{th:main} is $690\,378\,000d$.

\section{Anticomplete or dense blockades}\label{sec:pt-mixed}

    Fix an integer $t\ge7$.

    A \emph{blockade} in a graph $G$ is an ordered family $(B_1,\ldots,B_k)$ of pairwise disjoint nonempty vertex sets.
    We call the sets $B_i$ its \emph{blocks}, $k$ its \emph{length} and $\min_i\chi(B_i)$ its \emph{mass}.
    For $0<q<1$, the blockade satisfies $\mathcal P(q)$ if for every $i<j$ and $v\in B_j$, either $v$ is anticomplete to $B_i$ or $\chi(B_i\setminus N_G(v))\le q\chi(B_i)$.
    The blockade is \emph{anticomplete} if the first alternative always holds and \emph{$(q,\chi)$-dense} if the second always holds.

    By Huang, Zhou and Zhou~\cite[Theorem~1.1]{HZZ-EH} and independently Nguyen~\cite[Theorem~1.2]{Nguyen}, there exists an integer $d\ge t+8$ such that every nonempty $P_t$-free graph on $M$ vertices contains a clique or a stable set of size at least $M^{2/d}$.
    Fix such a $d$ and put $s=2t+24$, $C=(s+2)(3t-4)+3$ and $b=(C+6)d$.
    These parameters are local to this section.
    For $t=7$ we take $d$ as in the introduction, so that $s=38$, $C=683$ and $b=689d$.

    \begin{theorem}\label{thm:blockades}
        Let $n\ge2$ be an integer and let $G$ be a $P_t$-free graph with $\chi(G)\ge n^b$.
        Then $G$ has an anticomplete or $(n^{-16},\chi)$-dense blockade of length $n$ and mass at least $n^{-b}\chi(G)$.
    \end{theorem}

    For any positive integer $m$, a set of chromatic number $a\ge2m$ can be partitioned into $m$ sets each of chromatic number at least $a/(2m)$.
    Indeed, successively remove $m-1$ sets of chromatic number $\lfloor a/m\rfloor$.
    At each step such a set exists because removing the preceding sets costs at most the sum of their chromatic numbers and adding a vertex increases the chromatic number by at most one.
    The remaining set has chromatic number at least $a-(m-1)\lfloor a/m\rfloor\ge\lfloor a/m\rfloor\ge a/(2m)$.

    Every $P_t$-free graph $G$ of chromatic number $a\ge2$ has a vertex whose neighborhood has chromatic number at least $a/(2t)$.
    Suppose to the contrary that $\Delta=\max_{v\in V(G)}\chi(N_G(v))<a/(2t)$.
    Let $F_1$ be a component of $G$ of chromatic number $a$ and choose $x_1\in F_1$.
    Let $F_2$ be a component of maximum chromatic number in $G[F_1\setminus(\{x_1\}\cup N_G(x_1))]$.
    Then $\chi(F_2)\ge a-1-\Delta>0$, and connectivity of $F_1$ gives a neighbor $x_2$ of $x_1$ that meets $F_2$.
    At step $i$ the path $x_1$-$\cdots$-$x_i$ is induced, with $F_i$ anticomplete to $\{x_1,\ldots,x_{i-1}\}$ and $x_i$ meeting $F_i$.
    For $i=2,\ldots,t-2$, let $F_{i+1}$ be a component of maximum chromatic number in $G[F_i\setminus N_G(x_i)]$.
    Thus $F_{i+1}\subseteq F_i$ and $x_i$ misses $F_{i+1}$.
    Since the components of $G[F_i\setminus N_G(x_i)]$ are pairwise anticomplete, $\chi(F_{i+1})=\chi(F_i\setminus N_G(x_i))\ge\chi(F_i)-\Delta\ge a-1-i\Delta>0$.
    Since $F_i$ is connected and $x_i$ meets $F_i$, some $x_{i+1}\in F_i\cap N_G(x_i)$ meets $F_{i+1}$.
    The choice of $F_i$ ensures that $x_{i+1}$ has no earlier neighbor on the path other than $x_i$, and $F_{i+1}$ is anticomplete to $\{x_1,\ldots,x_i\}$.
    Thus any neighbor $x_t$ of $x_{t-1}$ in $F_{t-1}$ completes an induced $P_t$, a contradiction.

    \begin{lemma}\label{lem:pt-split}
        Let $m\ge2$ be an integer, let $p\ge1$ and $0<q<1$, and put $\lambda=8tm/q$ and $a_r=\lambda^{3(r-2)}p$ for $2\le r\le t$.
        Suppose that a $P_t$-free graph $G$ has no blockade of length $m$ and mass at least $p$ satisfying $\mathcal P(q)$.
        Let $2\le r\le t$ be an integer and let $F,Y$ be disjoint vertex sets in $G$.
        Suppose that no $y\in Y$ starts an induced path on $r$ vertices with all its other vertices in $F$.
        Then there are pairwise disjoint sets $R_1,\ldots,R_k\subseteq F$, where $0\le k<m$, such that
        \begin{enumerate}
            \item $\chi(R_i)\ge a_r/q$ for each $i$ and $\chi(F\setminus\bigcup_{i=1}^kR_i)\le\lambda^2a_r$,
            \item for each $i$, every $v\in Y\cup\bigcup_{j>i}R_j$ is anticomplete to $R_i$ or satisfies $\chi(R_i\setminus N_G(v))\le a_r$.
        \end{enumerate}
    \end{lemma}
    \begin{proof}
        We induct on $r$.
        If $r=2$, then $Y$ is anticomplete to $F$.
        Take $R_1=F$ if $\chi(F)\ge a_2/q$, and take the empty family otherwise, since $1/q\le\lambda^2$.

        Let $r\ge3$, put $e=a_{r-1}$ and $L=\lambda^2e$, and note that $a_r=\lambda L$.
        If $\chi(F)<e/q$, the empty family suffices since $e/q\le\lambda^2a_r$.
        We may therefore assume that $\chi(F)\ge e/q$.

        \emph{Refining the family.}
        At each step we have an ordered family $(P_1,\ldots,P_f)$ of disjoint subsets of $F$ and a set $W=F\setminus\bigcup_{i=1}^f P_i$ of discarded vertices.
        Initially the family consists of $F$ alone and $W=\emptyset$.
        We maintain $\chi(P_i)\ge e/q$ for every $i$.
        Moreover, for $i<j$, each $v\in P_j$ either misses $P_i$ or satisfies $\chi(P_i\setminus N_G(v))\le e$.
        Since $e/q\ge p$ and $e\le q\chi(P_i)$, any $m$ parts in their current order would form the excluded blockade.
        Thus $f<m$ throughout.

        Fix a current part $P_i$ and a vertex $y\in Y$.
        Put $D=P_i\cap N_G(y)$ and $Z=P_i\setminus D$.
        No vertex of $D$ starts an induced $P_{r-1}$ into $Z$, since prepending $y$ would give an induced $P_r$ from $y$ into $F$.
        Apply the induction hypothesis with $Z$ in place of $F$ and $D$ in place of $Y$.
        We obtain an ordered family $(S_1,\ldots,S_h)$ of disjoint subsets of $Z$, where $0\le h<m$ and $\chi(S_j)\ge e/q$ for every $j$.
        Put $Z_0=Z\setminus\bigcup_{j=1}^h S_j$, so $\chi(Z_0)\le L$.
        For each $j$, every $v\in D\cup\bigcup_{j'>j}S_{j'}$ either misses $S_j$ or satisfies $\chi(S_j\setminus N_G(v))\le e$.

        Thus $P_i$ is the disjoint union of $D$, $Z_0$ and $\bigcup_{j=1}^h S_j$.
        We change the current family only in the following two cases.
        \begin{enumerate}
            \item If $\chi(D),\chi(Z)\ge2L$, replace $P_i$ by $S_1,\ldots,S_h,D$ in this order and add $Z_0$ to $W$.
            Here $h\ge1$ since $\chi(Z)>\chi(Z_0)$, and $\chi(D)\ge2L\ge e/q$.
            \item If $\chi(D)<2L$ and $h\ge2$, replace $P_i$ by $S_1,\ldots,S_h$ in this order and add $D\cup Z_0$ to $W$.
        \end{enumerate}
        In either case the new parts occupy the former position of $P_i$, with all other parts unchanged.
        We reindex the parts in this order, increasing $f$ by $h$ in the first case and by $h-1$ in the second.
        The induction hypothesis gives the required relations among the new parts, including the relations from $D$ to the $S_j$ in the first case.
        Every new part is contained in $P_i$, so its vertices still satisfy the conditions on parts preceding $P_i$.
        If $v$ belongs to a part following $P_i$, then $v$ misses every new part when it misses $P_i$, and otherwise $\chi(S\setminus N_G(v))\le\chi(P_i\setminus N_G(v))\le e$ for every new part $S$.
        Thus both conditions on the current family are preserved.

        \emph{The family at termination.}
        Continue as long as some choice of $P_i$, $y$ and the family given by induction permits a replacement.
        Each replacement increases $f$ and adds a set of chromatic number at most $3L$ to $W$.
        Hence there are fewer than $m$ replacements.
        Denote the family at termination by $(P_1,\ldots,P_f)$ in its final order.
        Its members partition $F\setminus W$, where $\chi(W)\le3mL$.

        Fix $i\in[f]$.
        We shall remove two subsets of this final part $P_i$ to enforce the required condition for all $y\in Y$ at once.
        Put
        \[
            U_i=\{v\in P_i:\chi(P_i\cap N_G(v))\le3L\},\qquad
            V_i=\{v\in P_i:\chi(P_i\setminus N_G(v))\le4L\}.
        \]
        For any $y\in Y$, form $D=P_i\cap N_G(y)$ and $Z=P_i\setminus D$ anew.
        If $\chi(D)\ge2L$, then $\chi(Z)<2L$ since the first replacement is impossible.
        If $\chi(D)<2L$, we claim that $D\subseteq U_i\cup V_i$.

        To prove the claim, apply the induction hypothesis again to $Z,D$.
        The resulting family inside $Z$ has at most one part, since otherwise the second replacement would still be possible at $P_i$.
        Denote this part by $S$, taking $S=\emptyset$ if the family is empty.
        Then $\chi(Z\setminus S)\le L$, so $\chi(P_i\setminus S)\le\chi(D)+\chi(Z\setminus S)\le3L$.
        If $v\in D$ misses $S$, all its neighbors in $P_i$ lie in $P_i\setminus S$, so $v\in U_i$.
        If $v$ meets $S$, the induction hypothesis gives $\chi(S\setminus N_G(v))\le e$.
        Thus $\chi(P_i\setminus N_G(v))\le3L+e\le4L$ and $v\in V_i$, proving the claim.

        Every neighborhood in $G[U_i]$ has chromatic number at most $3L$.
        The neighborhood bound above gives $\chi(U_i)\le6tL$ when $\chi(U_i)\ge2$, and the inequality also holds when $\chi(U_i)\le1$.
        If $\chi(V_i)\ge8mL/q$, partition $V_i$ into $m$ sets of chromatic number at least $4L/q$ each.
        For any vertex in a later set, its nonneighbors in an earlier set have chromatic number at most $4L$ by the definition of $V_i$.
        These sets form a $(q,\chi)$-dense blockade of mass at least $p$, a contradiction.
        Hence $\chi(V_i)<8mL/q$.

        \emph{Obtaining the sets in the statement.}
        For each $i\in[f]$ put $P_i'=P_i\setminus(U_i\cup V_i)$.
        Let $i_1<\cdots<i_k$ be precisely the indices with $\chi(P_i')\ge a_r/q$, and take $R_j=P_{i_j}'$ for $j\in[k]$.
        For $y\in Y$, the two cases above show that $y$ misses $P_i'$ if $\chi(P_i\cap N_G(y))<2L$ and otherwise $\chi(P_i'\setminus N_G(y))<2L\le a_r$.
        The relations between the $R_j$ follow from those between the corresponding $P_{i_j}$, since we took subsets in the same order and $e\le a_r$.
        Finally, the vertices of $F$ outside the $R_j$ consist of $W$, the sets $U_i\cup V_i$ and the sets $P_i'$ of chromatic number less than $a_r/q$.
        Consequently
        \[
            \chi\left(F\setminus\bigcup_{j=1}^k R_j\right)
            \le3mL+m(6tL+8mL/q+a_r/q)\le\lambda^2a_r,
        \]
        where $a_r=\lambda L$ and $\lambda=8tm/q$.
    \end{proof}

    \begin{lemma}\label{lem:pt-prescribe}
        Let $M\ge2^t$ be an integer and let $G$ be a $P_t$-free graph with $T=\chi(G)\ge M^C$.
        Then $G$ has a blockade of length $M$ and mass at least $M^{-C}T$ satisfying $\mathcal P(M^{-s})$.
    \end{lemma}
    \begin{proof}
        Suppose that no such blockade exists.
        Set $m=M$, $p=M^{-C}T\ge1$ and $q=M^{-s}$ in Lemma~\ref{lem:pt-split}.
        Since $M\ge 2^t\ge8t$, we have $\lambda\le M^{s+2}$ and hence
        \[
            \lambda^2a_t=\lambda^{3t-4}p\le M^{-3}T<T/(2M).
        \]
        Since $T\ge M^C\ge2M$, partition $V(G)$ into $M$ sets $F_1,\ldots,F_M$ each of chromatic number at least $T/(2M)$.
        For each $i$, apply Lemma~\ref{lem:pt-split} with $F=F_i$, $Y=V(G)\setminus F_i$ and $r=t$.
        The path hypothesis holds for this choice of $Y$ because $G$ is $P_t$-free.
        Write $(R_{i,1},\ldots,R_{i,k_i})$ for the family obtained inside $F_i$.
        Since the part of $F_i$ outside its union has chromatic number at most $\lambda^2a_t<\chi(F_i)$, we have $k_i\ge1$.
        Take $B_i=R_{i,1}$ for each $i$.
        These sets are disjoint because $B_i\subseteq F_i$, and each has chromatic number at least $a_t/q\ge p$.
        For $i<j$, every $v\in B_j$ belongs to $F_j\subseteq V(G)\setminus F_i$, the set used as $Y$ in the application for $F_i$.
        Thus $v$ misses $B_i$ or satisfies $\chi(B_i\setminus N_G(v))\le a_t\le q\chi(B_i)$, so $(B_1,\ldots,B_M)$ is the forbidden blockade.
    \end{proof}

    \begin{lemma}\label{lem:pt-price}
        Let $B$ be a nonempty vertex set partitioned into $\ell$ nonempty classes.
        There is a probability distribution $\mu$ on these classes such that every union $U$ of classes satisfies $\mu(U)\le(1+\ln\ell)\chi(U)/\chi(B)$, where $\mu(U)$ denotes the total probability of the classes in $U$.
    \end{lemma}
    \begin{proof}
        Use the greedy algorithm for weighted set cover, with the classes as elements and each union $U$ of classes available at cost $\chi(U)$.
        Initially all classes are uncovered.
        At each step choose a union $U$ minimizing $\chi(U)/h$ among the unions containing at least one uncovered class, where $h$ is the number of uncovered classes in $U$.
        Assign each of these $h$ classes the price $\chi(U)/h$ and mark them covered.
        Repeat until all classes are covered.
        The total price is the sum of the chromatic numbers of the chosen unions and is at least $\chi(B)$ because the unions cover $B$.

        Fix a union $W$ of $k$ classes and list its classes in the order in which they are covered, breaking ties arbitrarily.
        At the start of the step in which the $i$th class receives its price, at least $k-i+1$ classes in $W$ are still uncovered.
        Since $W$ is available, the price of the $i$th class is at most $\chi(W)/(k-i+1)$.
        The total price of $W$ is therefore at most $\chi(W)\sum_{j=1}^k1/j\le(1+\ln\ell)\chi(W)$.
        Dividing all prices by their sum gives the required distribution.
    \end{proof}

    \begin{proof}[Proof of Theorem~\ref{thm:blockades}]
        Put $M=n^d$ and $T=\chi(G)$, so $M\ge2^{t+8}$ and $T\ge M^{C+6}$.
        By Lemma~\ref{lem:pt-prescribe} there is a blockade $(B_1,\ldots,B_M)$ of mass at least $M^{-C}T$ satisfying $\mathcal P(M^{-s})$.
        For $v\in B_j$, define $\sigma_v\in\{0,1\}^{j-1}$ by setting $\sigma_v(i)=1$ if and only if $v$ has a neighbor in $B_i$.
        Partition each $B_j$ into classes of vertices with the same vector and let $\mu_j$ be the distribution on these classes given by Lemma~\ref{lem:pt-price}.
        Since there are at most $2^{j-1}$ classes in $B_j$, we have $\mu_j(U)\le2M\chi(U)/\chi(B_j)$ for every union $U$ of classes.
        Independently for each $j$, sample a class $C_j\subseteq B_j$ according to $\mu_j$ and write $\rho_j$ for its common vector.
        Form a graph $J$ on the block indices $[M]$ by making $i<j$ adjacent precisely when $\rho_j(i)=1$.
        Thus $ij\in E(J)$ means that each vertex of $C_j$ meets $B_i$, with no requirement that it meet $C_i$.

        We first ensure that $J$ is $P_t$-free by realizing each of its induced subgraphs on $t$ vertices in $G$.
        In $B_j$, prescribing the values of at most $t-1$ coordinates specifies a union $U$ of classes.
        Call the prescription small if $\chi(U)<M^{-(t+5)}\chi(B_j)$.
        A fixed small prescription in $B_j$ is satisfied by $\rho_j$ with probability $\mu_j(U)<2M^{-(t+4)}$.
        Summing over all blocks and prescriptions, we find that the probability that any sampled vector satisfies a small prescription is at most
        \[
            M\sum_{h=0}^{t-1}\binom{M}{h}2^h\cdot 2M^{-(t+4)}
            \le 4\cdot 2^{t-1}M^{-4}<1/4.
        \]
        Suppose that no sampled vector satisfies a small prescription.
        Fix a set $I$ of $t$ indices and choose vertices $v_j\in B_j$ for $j\in I$ in decreasing order of $j$.
        At step $j$, let $W_j$ be the set of vertices of $B_j$ whose vectors agree with $\rho_j$ on all smaller indices in $I$.
        We have $C_j\subseteq W_j\subseteq B_j$, since membership in $W_j$ prescribes only those coordinates.
        This prescription uses at most $t-1$ coordinates and is satisfied by $\rho_j$, so $\chi(W_j)\ge M^{-(t+5)}\chi(B_j)$.
        Each already chosen $v_k$ belongs to $W_k$ and hence satisfies $\sigma_{v_k}(j)=\rho_k(j)$.
        If $jk\notin E(J)$, then $v_k$ is anticomplete to $B_j$.
        If $jk\in E(J)$, then $v_k$ meets $B_j$ and $\mathcal P(M^{-s})$ gives $\chi(B_j\setminus N_G(v_k))\le M^{-s}\chi(B_j)$.
        Since $(t-1)M^{-s}<M^{-(t+5)}$, some vertex $v_j\in W_j$ satisfies all required adjacencies.
        The chosen vertices induce a copy of $J[I]$ in $G$.
        In particular, $J$ is $P_t$-free.

        We next ensure that a clique or stable set of $2n$ indices in $J$ yields at least $n$ blocks of sufficient mass.
        For $I\subseteq[M]$ of size $2n$, $e\in\{0,1\}$ and $j\in I$, let $U_j(I,e)$ consist of the vertices of $B_j$ whose vectors take value $e$ on all indices in $I$ smaller than $j$.
        Call $j$ bad for $(I,e)$ if $\mu_j(U_j(I,e))<M^{-4}$.
        For a fixed pair $(I,e)$ with at least $n$ bad indices, independence implies that the probability of sampling a class in $U_j(I,e)$ for every $j\in I$ is at most $M^{-4n}$.
        There are at most $2M^{2n}$ pairs, so the probability that this happens for any pair with at least $n$ bad indices is at most $2M^{2n}M^{-4n}<1/4$.

        Choose an outcome avoiding both types of events.
        Since $J$ is $P_t$-free and $M^{2/d}=n^2\ge2n$, the choice of $d$ gives a set $I$ of $2n$ indices inducing a stable set or a clique in $J$.
        Put $e=0$ in the former case and $e=1$ in the latter.
        By the definition of $J$, we have $C_j\subseteq U_j(I,e)\subseteq B_j$ for every $j\in I$.
        Since the second type of event was avoided, fewer than $n$ indices in $I$ are bad for $(I,e)$.
        Choose $n$ good indices $j_1<\cdots<j_n$ in $I$.
        Our new blockade is $(U_{j_1}(I,e),\ldots,U_{j_n}(I,e))$.
        In forming each $U_{j_a}(I,e)$ we keep the prescription on all earlier indices in $I$, including those outside $\{j_1,\ldots,j_n\}$.
        For each retained set the bound on $\mu_j$ gives $\chi(U_j(I,e))\ge M^{-4}\chi(B_j)/(2M)\ge M^{-6}\chi(B_j)\ge n^{-b}T$.
        If $e=0$, every vertex of a later retained set misses each earlier original block $B_i$ with $i\in I$, so the retained sets are pairwise anticomplete.
        If $e=1$, each vertex $v$ of a later retained set meets every earlier block $B_i$ whose index was retained.
        Hence $\chi(U_i(I,e)\setminus N_G(v))\le M^{-s}\chi(B_i)\le M^{6-s}\chi(U_i(I,e))$.
        Since $M^{6-s}\le n^{-16}$, this proves the theorem.
    \end{proof}

\section{Choosing cliques in two sets}\label{sec:cross}

    Let $F\subseteq V(G)$ and $x\in V(G)\setminus F$.
    If there is no induced $P_4$ from $x$ into $F$, each component $C$ of $G[F\setminus N(x)]$ is a module of $G[F]$.
    Indeed, suppose that $a\in F\setminus C$ is mixed on $C$.
    Then $a$ must be adjacent to $x$, since otherwise $a$ would belong to $C$.
    As $C$ is connected, there is an edge $bc$ in $C$ with $ab\in E(G)$ and $ac\notin E(G)$.
    Then $x$-$a$-$b$-$c$ is the excluded induced path.

    For integers $m\ge2$, $n\ge1$ and $h\ge4m$, construct a graph $G$ on $m$ families of $n$ pairwise anticomplete $h$-cliques, with all $mn$ cliques disjoint.
    Label the vertices of each clique bijectively by $[h]$.
    Make two vertices in different families adjacent exactly when their labels differ.
    Each vertex has just one nonneighbor in each clique in another family.
    Each label class is stable, so $\omega(G)=h$.
    For $n\ge100m^2$, the partitions of the cliques into singletons satisfy the partition hypothesis of the lemma.
    Indeed, each part has size $1\le h/(4m)$, and the nonneighbors of a vertex in each clique of a later family lie in a single part, with no exceptional indices.
    The conclusion would give $\omega(G)>mh/2$, contrary to $h\le mh/2$.

    To verify that $G$ is $P_7$-free, observe that a vertex nonadjacent to both ends of an edge must belong to the family of one of its ends, since otherwise its label would equal two distinct labels.
    Suppose that $v_1$-$\cdots$-$v_7$ is an induced path.
    Applying this observation to $v_1v_2$ shows that $v_4,\ldots,v_7$ all belong to the families of $v_1$ and $v_2$.
    These families are distinct, since a single family induces a disjoint union of cliques and cannot contain the induced path $v_4$-$v_5$-$v_6$-$v_7$.
    Each of $v_1$ and $v_2$ is nonadjacent to both ends of every edge of this four-vertex path.
    Thus each such edge has an end in each of the two families.
    Applying the same observation to $v_6$ and $v_7$, which now belong to distinct families, shows that each edge of $v_1$-$v_2$-$v_3$-$v_4$ also joins the two families.
    Consequently $v_1v_4$, $v_1v_6$ and $v_3v_6$ are nonedges between different families.
    They force $v_4$, $v_1$, $v_6$ and $v_3$ to have the same label, contrary to the edge $v_3v_4$.

    A module is \emph{strong} if every module intersecting it contains it or is contained in it.
    
    \begin{lemma}\label{lem:modules}
        Let $F$ be a graph on at least two vertices.
        Its maximal proper strong modules partition $V(F)$.
        If $F$ or its complement is disconnected, the parts are the components of the disconnected graph.
        Otherwise every proper module of $F$ lies in a part.
    \end{lemma}
    \begin{proof}
        Suppose first that $F$ is disconnected.
        Each component $C$ is a strong module.
        Indeed, if a module $M$ intersects both $C$ and its exterior, every vertex of $C\setminus M$ has a nonneighbor in $M\setminus C$ and is therefore anticomplete to $M$.
        Connectivity of $C$ forces $C\subseteq M$.
        Thus every module intersecting more than one component is a union of components.
        A proper union of two or more components is not strong, since it intersects the union of one of those components and an omitted component without either union containing the other.
        It follows that the maximal proper strong modules are exactly the components.
        If the complement of $F$ is disconnected, the conclusion follows by applying this argument to the complement, since complementation preserves modules and strong modules.

        Suppose now that both $F$ and its complement are connected.
        Let $A$ and $B$ be distinct maximal proper modules and suppose that $A\cap B\ne\emptyset$.
        Their union is a module because each vertex outside the union has constant adjacency to $A$ and to $B$, and the two adjacencies agree on $A\cap B$.
        Maximality gives $A\cup B=V(F)$, and both $A\setminus B$ and $B\setminus A$ are nonempty.
        Each vertex of $A\setminus B$ is complete or anticomplete to $B$, and each vertex of $B\setminus A$ is complete or anticomplete to $A$.
        Thus the adjacency of any pair with one vertex in each difference determines all adjacencies between the three sets $A\setminus B$, $B\setminus A$ and $A\cap B$.
        They are pairwise complete or pairwise anticomplete, contradicting connectivity of the complement or of $F$, respectively.
        The maximal proper modules are therefore disjoint and cover $V(F)$ since singletons are modules.
        Every proper module lies in a maximal proper module.
        Consequently, every module intersecting a maximal proper module $A$ is contained in $A$ or equals $V(F)$, so $A$ is strong.
        Thus the maximal proper modules are precisely the maximal proper strong modules in this case.
    \end{proof}

    For each nonempty $F\subseteq V(G)$, the \emph{strong module tree} of $G[F]$ has the strong modules of $G[F]$ as its nodes, with root $F$.
    The parent of a proper strong module is the smallest strong module properly containing it, which is unique since intersecting strong modules are nested.
    A node $U$ is a \emph{join node} if the complement of $G[U]$ is disconnected.

    For the rest of this section fix $D\ge10^6$ and $1\le\ell\le D/1000$, and let $G$ satisfy $w=\omega(G)\ge2$ and $T=\chi(G)>w^D$.
    Assume that $\chi(S)\le T(\omega(S)/w)^D$ for every $S\subseteq V(G)$ and that $\chi(S)\le\omega(S)^{D+2\ell}$ for every proper subset $S$ of $V(G)$.

    For nonempty $F\subseteq V(G)$ and $0<s<1$, consider each join node $U$ in the strong module tree of $G[F]$ with $\omega(U)\ge sw$.
    Let $J_U$ be the union of the children $V$ of $U$ with $\omega(V)<s^{5/4}w$.
    Write $Z(F,s)$ for the union of the sets $J_U$ over these join nodes and put $Z(\emptyset,s)=\emptyset$.

    \begin{lemma}\label{lem:cross-small}
        For every $F\subseteq V(G)$ and $0<s<1$ we have $\chi(Z(F,s))\le T s^{D/5}$.
        If $C$ is a connected module of $G[F]$ with $\omega(C)\ge sw$, there are pairwise disjoint, pairwise complete strong modules of $G[F]$ contained in $C$, each of clique number at least $s^{5/4}w$, whose union contains $C\setminus Z(F,s)$.
    \end{lemma}
    \begin{proof}
        Assume $F\ne\emptyset$, since both assertions hold for $F=\emptyset$.
        For each node $U$ of the strong module tree of $G[F]$, the subtree rooted at $U$ is the strong module tree of $G[U]$.
        Indeed, a set $V\subseteq U$ is a module of $G[U]$ if and only if it is a module of $G[F]$, since every vertex of $F\setminus U$ is complete or anticomplete to $U$.
        Moreover, any module of $G[F]$ that intersects $V$ and is not contained in $U$ contains $U$ by the strength of $U$.
        Thus $V$ is strong in $G[U]$ if and only if it is strong in $G[F]$.
        In particular, the children of a nonsingleton node $U$ are the parts of the partition in Lemma~\ref{lem:modules} applied to $G[U]$.
        At a join node these parts are pairwise complete.
        More generally, any two incomparable nodes are disjoint modules of $G[F]$ and hence are complete or anticomplete to each other.

        For the second assertion take $C$ itself if it is strong, since $sw\ge s^{5/4}w$.
        Otherwise, let $U$ be the smallest node containing $C$.
        Then $C$ is a proper module of $G[U]$ contained in no child of $U$.
        If $G[U]$ were disconnected, connectivity of $C$ would put $C$ in one component, hence in one child of $U$.
        If both $G[U]$ and its complement were connected, Lemma~\ref{lem:modules} would again put $C$ in one child.
        Thus $U$ is a join node.
        Every child intersecting $C$ is contained in $C$ by the strength of the child, so $C$ is the union of these children.
        Take just those children in $C$ of clique number at least $s^{5/4}w$.
        Since $\omega(U)\ge\omega(C)\ge sw$, all other children in $C$ lie in $J_U\subseteq Z(F,s)$.

        To bound $\chi(Z(F,s))$, assume that $Z(F,s)\ne\emptyset$, so $sw>s^{5/4}w>1$.
        Let $\mathcal U$ be the family of join nodes $U$ with $\omega(U)\ge sw$ and $J_U\ne\emptyset$.
        For each $U\in\mathcal U$, the children in $J_U$ are pairwise complete, so their clique numbers sum to $\omega(J_U)$.
        Applying the relative bound on chromatic number to these children gives
        \[
            \chi(J_U)\le T\sum_{V\subseteq J_U}\left(\frac{\omega(V)}w\right)^D
            \le T s^{5(D-1)/4}\frac{\omega(J_U)}w,
        \]
        where the sum is over children $V$ of $U$ contained in $J_U$.

        To combine these bounds, we group the nodes of $\mathcal U$ so that incomparable nodes in each group are anticomplete.
        Let $\mathcal L$ consist of the inclusion-minimal strong modules of $G[F]$ of clique number at least $sw$.
        These modules are disjoint.
        For each $L\in\mathcal L$ choose a representative $v_L\in L$, and put $H=G[\{v_L:L\in\mathcal L\}]$.
        For distinct $L,L'\in\mathcal L$, we have $v_Lv_{L'}\in E(H)$ exactly when $L$ and $L'$ are complete to each other.
        Thus a clique of $k$ representatives gives a clique of size at least $ksw$ in $G$ by taking a maximum clique in each of the corresponding modules.
        Hence $\omega(H)\le1/s$.
        Each member of $\mathcal L$ has at least two vertices since $sw>1$.
        Hence $H$ is a proper induced subgraph of $G$, and the bound for proper subsets gives $\chi(H)\le s^{-D-2\ell}$.
        Fix such a coloring of $H$.
        Each $U\in\mathcal U$ contains a member $L\in\mathcal L$, since $U$ itself is a strong module of clique number at least $sw$.
        Choose such an $L$ and assign $U$ the color of $v_L$.

        Incomparable nodes in $\mathcal U$ assigned the same color contain distinct nonadjacent representatives and are therefore anticomplete.
        If $U',U\in\mathcal U$ and $U'\subsetneq U$, then the child of $U$ containing $U'$ has clique number at least $sw$ and is disjoint from $J_U$.
        Since $U$ is a join node, $J_U$ is complete to $J_{U'}$.
        Thus along any inclusion chain $\mathcal C$ in $\mathcal U$ we have $\sum_{U\in\mathcal C}\omega(J_U)\le w$.

        Fix a color of $H$ and consider the nodes assigned that color.
        The union of their sets $J_U$ can be colored with at most the maximum of $\sum_{U\in\mathcal C}\chi(J_U)$ over chains $\mathcal C$ of these nodes.
        Indeed, starting at the maximal nodes, reuse the same palette on incomparable branches and reserve $\chi(J_U)$ colors for $J_U$ before passing the remaining colors to the descendants of $U$.
        By the bound on $\chi(J_U)$ and the chain inequality, at most $Ts^{5(D-1)/4}$ colors suffice for each group.
        Using disjoint palettes for different groups gives $\chi(Z(F,s))\le Ts^{5(D-1)/4-D-2\ell}\le Ts^{D/5}$, since $5(D-1)/4-D-2\ell\ge D/5$.
    \end{proof}

    Given a clique $R\subseteq F\subseteq V(G)$ and $0<r<1$, consider the strong modules of $G[F]$ intersecting $R$ and having clique number at least $rw$.
    For each inclusion-minimal member $U$ of this family mark one vertex of $U\cap R$.
    Write $A(F,R,r)\subseteq R$ for the set of marked vertices, taking it empty if the family is empty.
    The minimal members are disjoint and pairwise complete since each intersects the clique $R$, so $|A(F,R,r)|\le1/r$.
    Every member of the family contains a minimal member and hence a marked vertex.

    \begin{lemma}\label{lem:cross-two}
        Let $X,Y$ be disjoint vertex sets, let $R\subseteq Y$ be a clique and let $0<\tau<1$.
        Suppose that no vertex of $X$ starts an induced $P_4$ into $Y$, and no vertex of $R$ starts an induced $P_4$ into $X$.
        Assume that $R$ avoids $Z(Y,2^{-i}\tau)$ for all integers $i\ge1$.
        For every $x\in X$, suppose that each component of $G[Y\setminus N(x)]$ intersecting $R$ has clique number less than $\tau w$.
        Then there is $E\subseteq X$ with $\chi(E)\le T\tau^{D/24}$ such that, for every clique $K\subseteq X\setminus E$, at most $16\tau^{7/16}w$ vertices of $R$ fail to be complete to $K$.
    \end{lemma}
    \begin{proof}
        For $x\in X$ not complete to $R$, all vertices of $R\setminus N(x)$ lie in one component $C_x$ of $G[Y\setminus N(x)]$ because $R$ is a clique.
        The absence of an induced $P_4$ from $x$ into $Y$ makes $C_x$ a module of $G[Y]$ by the observation at the start of this section.
        For $s=2^{-i}\tau$ with $i\ge1$, let $X_s$ consist of the vertices $x\in X$ not complete to $R$ for which $sw\le\omega(C_x)<2sw$.
        Since $\omega(C_x)<\tau w$ by hypothesis, the sets $X_s$ partition the vertices of $X$ not complete to $R$.
        Fix $s$ with $X_s\ne\emptyset$.

        In the strong module tree of $G[Y]$, take the inclusion-maximal nodes of clique number at most $2sw$.
        They partition $Y$ since $2sw>1$ and the singletons are nodes.
        Intersect these nodes with $R$ and omit empty intersections to obtain a partition $\mathcal P_s$ of $R$.
        Each part has size at most $2sw$, since $R$ is a clique.
        In the same tree mark $A_s=A(Y,R,s^{5/4})\subseteq R$.

        Fix $x\in X_s$.
        Since $R$ avoids $Z(Y,s)$, we have $R\setminus N(x)\subseteq C_x\setminus Z(Y,s)$.
        By Lemma~\ref{lem:cross-small} the latter set is covered by disjoint pairwise complete strong modules of $G[Y]$ contained in $C_x$, each of clique number at least $s^{5/4}w$.
        There are fewer than $2s^{-1/4}$ such modules since their clique numbers sum to at most $\omega(C_x)<2sw$.
        Each of them lies in a unique maximal node used to define $\mathcal P_s$, since its own clique number is at most $\omega(C_x)<2sw$.
        Thus $R\setminus N(x)$ intersects at most $2s^{-1/4}$ parts of $\mathcal P_s$.

        If $z\in R\setminus N(x)$ lies in a part $P$, let $V$ be the covering module containing $z$.
        Then $V\cap R\subseteq P$, and $V$ contains a marked vertex $y\in A_s$ since $V$ intersects $R$ and $\omega(V)\ge s^{5/4}w$.
        Hence $y\in P$ and $xy\notin E(G)$, the latter because $V\subseteq C_x$.

        For $y\in A_s\subseteq R$, there is no induced $P_4$ from $y$ into $X_s$, since $X_s\subseteq X$.
        Hence every component of $G[X_s\setminus N(y)]$ is a module of $G[X_s]$.
        Let $E_s$ be the union of $Z(X_s,s^{1/4})$ and, for each $y\in A_s$, all components of $G[X_s\setminus N(y)]$ of clique number less than $s^{1/4}w$.
        For fixed $y$ these components are pairwise anticomplete, so their union has chromatic number at most $Ts^{D/4}$ by the relative bound on chromatic number.
        Lemma~\ref{lem:cross-small} with parameter $s^{1/4}$ and the bound $|A_s|\le s^{-5/4}$ give
        \[
            \chi(E_s)\le T\left(s^{D/20}+s^{D/4-5/4}\right)\le 2Ts^{D/24}.
        \]

        The set $E_s\subseteq X_s$ was chosen using only $X_s$ and the marks in $R$.
        Now fix any clique $K\subseteq X\setminus E_s$ and put $K_s=K\cap X_s$.
        For the second choice of representatives use the strong module tree of $G[X_s]$ and mark $A'_s=A(X_s,K_s,s^{5/16})\subseteq K_s$.
        Suppose a part $P\in\mathcal P_s$ contains a nonneighbor $z$ of some $x\in K_s$.
        As shown above, $P$ contains a vertex $y\in A_s$ nonadjacent to $x$.
        Let $D_y(x)$ be the component of $G[X_s\setminus N(y)]$ containing $x$.
        Since $x\notin E_s$, we have $\omega(D_y(x))\ge s^{1/4}w$ and $x\notin Z(X_s,s^{1/4})$.
        Lemma~\ref{lem:cross-small} applied to $D_y(x)$ gives a strong module of $G[X_s]$ containing $x$, contained in $D_y(x)$ and of clique number at least $(s^{1/4})^{5/4}w=s^{5/16}w$.
        This module contains $x\in K_s$ and therefore contains a marked vertex $x'\in A'_s$.
        We have $x'\in D_y(x)$ and hence $x'y\notin E(G)$.
        Thus the pair $(x,z)\in K_s\times P$ gives a nonadjacent pair $(x',y)\in A'_s\times(A_s\cap P)$, possibly with $x'=x$ or $y=z$.


        Thus every part of $\mathcal P_s$ containing a nonneighbor of a vertex of $K_s$ also contains a nonneighbor of a vertex of $A'_s$.
        There are at most $s^{-5/16}$ vertices in $A'_s$, and each has nonneighbors in at most $2s^{-1/4}$ parts of $\mathcal P_s$ because $A'_s\subseteq X_s$.
        Counting all vertices of these parts bounds the number of vertices of $R$ not complete to $K_s$ by $s^{-5/16}\cdot2s^{-1/4}\cdot2sw=4s^{7/16}w$.

        Take $E=\bigcup_s E_s$, where the union is over the values of $s$ with $X_s\ne\emptyset$.
        Summing the bounds for $\chi(E_s)$ over $s=2^{-i}\tau$ with $i\ge1$ gives $\chi(E)\le2T\tau^{D/24}/(2^{D/24}-1)\le T\tau^{D/24}$.
        For any clique $K\subseteq X\setminus E$, we have $K\subseteq X\setminus E_s$ for every $s$, so the preceding estimates apply to all $K_s=K\cap X_s$ at once.
        All vertices in $K\setminus\bigcup_s K_s$ are complete to $R$ by the definition of the sets $X_s$.
        Thus at most $\sum_{i\ge1}4(2^{-i}\tau)^{7/16}w=4\tau^{7/16}w/(2^{7/16}-1)<16\tau^{7/16}w$ vertices of $R$ fail to be complete to $K$.
    \end{proof}

\section{Amplifying a dense blockade in a \texorpdfstring{$P_7$}{P7}-free graph}\label{sec:cross-pair}

    \begin{lemma}\label{lem:pair}
        Let $b\ge1$, $D\ge10^6b$ and $1\le\ell\le D/1000$.
        Let $G$ be $P_7$-free with $w=\omega(G)\ge2$ and $T=\chi(G)>w^D$.
        Suppose that $\chi(S)\le T(\omega(S)/w)^D$ for every $S\subseteq V(G)$ and $\chi(S)\le\omega(S)^{D+2\ell}$ for every proper subset $S$ of $V(G)$.
        Suppose also that, for every integer $n\ge2$, each induced subgraph $F$ of $G$ with $\chi(F)\ge n^b$ has an anticomplete or $(n^{-16},\chi)$-dense blockade of length $n$ and mass at least $n^{-b}\chi(F)$.
        Then every $U\subseteq V(G)$ with $\chi(U)\ge T/1000^b$ contains two disjoint anticomplete sets each of chromatic number at least $1000^{-b}\chi(U)$.
    \end{lemma}
    \begin{proof}
        Suppose that some $U$ violates the conclusion and put $B=2b+2$.
        Since $\chi(U)\ge T/1000^b>2^D/1000^b\ge1000^b$, we may apply the blockade hypothesis to $G[U]$ with $n=1000$.
        Any two blocks of an anticomplete blockade given by the hypothesis would contradict the choice of $U$.
        Thus we obtain a dense blockade of mass at least $1000^{-b}\chi(U)\ge1000^{-B}T$.

        Among all $(m^{-16},\chi)$-dense blockades in $G[U]$ of length $m\ge1000$ and mass at least $m^{-B}T$, fix one of maximum length, say $(S_1,\ldots,S_m)$.
        We have $m\le w$.
        Indeed, choose one vertex from each block in reverse order, requiring the chosen vertices to form a clique.
        At step $j$, the union of the nonneighbors in $S_j$ of the vertices already chosen has chromatic number at most $(m-1)m^{-16}\chi(S_j)<\chi(S_j)$.
        Thus a common neighbor in $S_j$ is available at every step.

        \emph{Choosing the candidate cliques.}
        Put $n=100m^2\le m^3$, $h=\lceil3w/m\rceil$ and $\tau=m^{-8}$.
        Return to the full blocks $S_m,\ldots,S_1$ in this order.
        In each $S_j$ we shall choose $n$ disjoint pairwise anticomplete sets $P_{j,i}$, each containing a candidate $h$-clique $K_{j,i}$ disjoint from $Z(P_{j,i},2^{-r}\tau)$ for every integer $r\ge0$.
        For each such clique we mark $A(P_{j,i},K_{j,i},\tau^{5/4})\subseteq K_{j,i}$ as in Section~\ref{sec:cross}.

        At step $j$, the sets, cliques and marks in all $S_k$ with $k>j$ have already been fixed.
        Let $S'_j$ consist of the vertices of $S_j$ adjacent to every marked vertex in these later blocks, so $S'_m=S_m$.
        Each candidate clique contributes at most $\tau^{-5/4}=m^{10}$ marks.
        Each marked vertex in a later block excludes a subset of $S_j$ of chromatic number at most $m^{-16}\chi(S_j)$ by density.
        There are at most $mnm^{10}$ marks, so
        \[
            \chi(S'_j)\ge(1-mnm^{10}m^{-16})\chi(S_j)
              \ge\tfrac12m^{-B}T\ge n^b,
        \]
        since $mnm^{10}m^{-16}=100m^{-3}$, $T>m^D$ and $n\le m^3$.
        Apply the blockade hypothesis to $G[S'_j]$ with length $n$.
        If the resulting blockade were $(n^{-16},\chi)$-dense, the same ordered blocks would form an $(n^{-16},\chi)$-dense blockade in $G[U]$, since $G[S'_j]$ is an induced subgraph of $G[U]$.
        Its mass would be at least $\tfrac12 n^{-b}m^{-B}T\ge n^{-B}T$ by $n\ge m^2$ and $B=2b+2$, contradicting the maximality of $m$ since $n>m$.
        Thus the new blockade consists of $n$ pairwise anticomplete blocks $P_{j,1},\ldots,P_{j,n}$ inside $S'_j$.
        Each has chromatic number at least $\tfrac12n^{-b}m^{-B}T\ge m^{-D/10}T$, where the last inequality uses $n\le m^3$ and $5b+3\le D/10$.

        Fix $P=P_{j,i}$.
        Before choosing $K_{j,i}$, we compare $P$ with each $Y=P_{k,\nu}$ for $k>j$ and $\nu\in[n]$.
        For this pair $(P,Y)$, let $X$ consist of the vertices of $P$ starting no induced $P_4$ into $Y$, and let $R$ consist of the vertices of $K_{k,\nu}$ starting no induced $P_4$ into $P$.
        We check the hypotheses of Lemma~\ref{lem:cross-two} for $X,Y,R$.
        Since $X\subseteq P$, no vertex of $R$ starts an induced $P_4$ into $X$.
        Also $R\subseteq K_{k,\nu}\subseteq Y$, so $R$ is a clique disjoint from $Z(Y,2^{-r}\tau)$ for every integer $r\ge0$ by the choice of $K_{k,\nu}$.

        Let $x\in X$ and let $C$ be a component of $G[Y\setminus N(x)]$ containing a vertex $y\in R$.
        Since $x$ starts no induced $P_4$ into $Y$, the set $C$ is a module of $G[Y]$.
        If $\omega(C)\ge\tau w$, then $y\notin Z(Y,\tau)$ and Lemma~\ref{lem:cross-small} gives a strong module of $G[Y]$ contained in $C$, containing $y$ and of clique number at least $\tau^{5/4}w$.
        Since $y\in K_{k,\nu}$, this module contains a vertex of $A(Y,K_{k,\nu},\tau^{5/4})$.
        This is impossible, as $x\in S'_j$ is adjacent to every marked vertex in $Y$ and misses $C$.
        Thus $\omega(C)<\tau w$.
        Lemma~\ref{lem:cross-two} now gives a set $E_{P,Y}\subseteq X$ with $\chi(E_{P,Y})\le T\tau^{D/24}$.
        For any clique $K\subseteq P\setminus E_{P,Y}$, the clique $K\cap X$ lies in $X\setminus E_{P,Y}$, so at most $16\tau^{7/16}w$ vertices of $R$ fail to be complete to $K\cap X$.

        The sets $X$ and $R$ depend on the pair $(P,Y)$.
        To make one choice of $K_{j,i}$ valid for every later block, put
        \[
            P'=P\setminus\left(\bigcup_{k>j,\,\nu\in[n]} E_{P,P_{k,\nu}}
                           \ \cup\ \bigcup_{r\ge0} Z(P,2^{-r}\tau)\right).
        \]
        By Lemma~\ref{lem:cross-small}, the sum of the chromatic numbers of the sets in the second union is at most $T\sum_{r\ge0}(2^{-r}\tau)^{D/5}\le 2T\tau^{D/24}$.
        The union of all deleted sets therefore has chromatic number at most $(mn+2)T\tau^{D/24}\le m^{4-D/3}T\le\tfrac12m^{-D/10}T$.
        Hence $\chi(P')\ge\chi(P)-\chi(P\setminus P')\ge\tfrac12m^{-D/10}T$.
        By the assumed bound $\chi(P')\le T(\omega(P')/w)^D$, we have $\omega(P')\ge2^{-1/D}m^{-1/10}w\ge4w/m\ge h$, where the last inequality uses $m\le w$.
        Choose an $h$-clique $K_{j,i}\subseteq P'$ and mark $A(P,K_{j,i},\tau^{5/4})$ in the tree of $G[P]$.
        Thus $P'$ restricts the choice of the clique, while the original block $P$ determines the marked vertices and the paths into $P$ at subsequent steps.
        Repeating this choice for all $i\in[n]$ completes step $j$.

        \emph{Selecting one clique per block.}
        Once all the candidates are fixed, choose $I_1,\ldots,I_m$ independently and uniformly from $[n]$.
        For each $j<k$, put $P=P_{j,I_j}$ and $Y=P_{k,I_k}$.
        Use the sets $X\subseteq P$ and $R\subseteq K_{k,I_k}$ defined for this pair at step $j$.
        We specify deletions from the original selected cliques for each pair, performing all deletions simultaneously at the end.
        For this pair first request the deletion of $K_{j,I_j}\setminus X$ and $K_{k,I_k}\setminus R$.

        Condition on $I_j$.
        For a fixed vertex $x\in K_{j,I_j}$, at most one of $P_{k,1},\ldots,P_{k,n}$ admits an induced $P_4$ from $x$.
        Indeed, two such paths into different sets would share only $x$, and there would be no edges between their other vertices because the sets are anticomplete.
        Joining the paths at $x$ would give an induced $P_7$.


        Hence the probability that $x\notin X$ is at most $1/n$, and the expected size of $K_{j,I_j}\setminus X$ is at most $h/n$.
        Conditioning instead on $I_k$, each vertex of $K_{k,I_k}$ can start such a path into at most one of the anticomplete sets $P_{j,1},\ldots,P_{j,n}$.
        This gives the bound $h/n$ for the expected size of $K_{k,I_k}\setminus R$.

        For this pair also request the deletion of every vertex of $R$ that is not complete to $K_{j,I_j}\cap X$.
        There are at most $16\tau^{7/16}w$ such vertices since $K_{j,I_j}$ was chosen in $P'\subseteq P\setminus E_{P,Y}$.

        For each $j\in[m]$, let $K_j^*$ consist of the vertices of $K_{j,I_j}$ left after the deletions for all pairs.
        Fix $j<k$ and take $X,R$ for this pair.
        Then $K_j^*\subseteq K_{j,I_j}\cap X$ and $K_k^*\subseteq R$.
        Every vertex of $K_k^*$ is complete to $K_{j,I_j}\cap X$ and hence to $K_j^*$.
        Thus $\bigcup_{j=1}^m K_j^*$ is a clique.
        Summing the numbers of requested deletions over all pairs counts each deleted vertex at least once.
        Thus the expected size of this clique is at least
        \[
            mh-\binom m2\left(\frac{2h}{n}+16\tau^{7/16}w\right)
            \ge 3w-\frac{4w}{100m}-\frac{8w}{m^{3/2}}>w,
        \]
        since $h\le4w/m$, $n=100m^2$, $\tau=m^{-8}$ and $m\ge1000$.
        This contradicts $w=\omega(G)$.
    \end{proof}

\section{Individual contacts on induced five-vertex paths}\label{sec:pt-single}

    Let $H$ be a finite graph, let $Y\subseteq V(H)$, and put $w=\omega(Y)\ge2$ and $T=\chi(Y)$.
    Assume that $D\ge2$, $T\ge w^D$ and $\chi(Z)\le T(\omega(Z)/w)^D$ for all $Z\subseteq Y$.
    For $r\in\{4,5\}$ and $\emptyset\ne X\subseteq V(H)$, let $B_r(X)$ consist of the vertices in $N_H(X)$ that start no induced $P_r$ into $X$.
    We compute $B_r(X)$ in $H$, even when $X\subseteq Y$.

    A nonempty set $S\subseteq X$ is \emph{admissible for $r$ in $X$} if no induced path on $r-1$ vertices in $H[X]$ has its first vertex in $S$ and all its other vertices in $X\setminus S$.

    Fix $0<\eta\le 1/8$ and put $k=\lceil\eta w\rceil$, $\beta=1-\eta/4$ and $E=(4/\eta+3)\beta^{D-2}T$.
    A nonempty set $U\subseteq Y$ satisfies the \emph{list condition} if, for every list of $k$ sets admissible for $4$ in $U$, some clique in $U$ of size greater than $(1-\eta/2)w$ is contained in more than $k/2$ entries of the list.
    We allow repetitions and count entries with multiplicity.

    \begin{lemma}\label{lem:pt-single}
        For every $A\subseteq Y$ with $\chi(A)>E$ there is a connected set $X\subseteq A$ with $\chi(X)\ge\chi(A)-E$ satisfying the list condition and $N_{H[A]}(X)\subseteq B_4(X)$.
        Every set $S$ admissible for $5$ in $X$ satisfies $\omega(S)>(1-5\eta/4)w$.
        In particular, $\omega(N_H(v)\cap X)>(1-5\eta/4)w$ for every $v\in B_5(X)$.
    \end{lemma}
    \begin{proof}
        For every nonempty $U\subseteq V(H)$, each $v\in N_H(U)$ and $r\in\{4,5\}$, we have $v\in B_r(U)$ if and only if $N_H(v)\cap U$ is admissible for $r$ in $U$.
        Indeed, prepending $v$ to a path witnessing failure of admissibility gives an induced $P_r$ from $v$ into $U$, and deleting $v$ reverses this operation.
        In particular, if $U\subseteq Y$ satisfies the list condition, then $\omega(B_4(U)\cap Y)<\eta w$.
        Otherwise take a $k$-clique in $B_4(U)\cap Y$ and list the neighborhoods in $U$ of its vertices.
        The clique supplied by the list condition, together with the vertices of the $k$-clique whose neighborhoods contain it, gives a clique in $Y$ of size greater than $(1-\eta/2)w+k/2\ge w$.

        For any $U\subseteq V(H)$, a nonempty set $S\subseteq U$ is admissible for $4$ in $U$ if and only if every component of $H[U\setminus S]$ is a module of $H[U]$.
        Indeed, if a vertex of $U$ is mixed on such a component, it belongs to $S$.
        By connectivity, the component contains an edge with exactly one end adjacent to this vertex, giving an induced $P_3$ starting in $S$ and continuing in $U\setminus S$.
        Conversely, the last two vertices of any such $P_3$ lie in a component on which its first vertex is mixed.

        \emph{Constructing the tree.}
        Starting with the root $A$, we construct a tree of subsets in which the children of each node are pairwise disjoint, pairwise anticomplete proper subsets of that node.
        At a node $U$ we either stop, retaining or discarding $U$ as a whole, or partition $U$ into its children and sets put aside for coloring.
        Only the children are processed further.
        The parameters $w,T,k,\eta$ are fixed throughout the construction.

        At a node $U$ with $\omega(U)\le\beta w$, discard $U$ and stop there.
        Otherwise, if $H[U]$ is disconnected, take its components as children.
        We may therefore assume that $H[U]$ is connected and $\omega(U)>\beta w$.

        Suppose first that $U$ satisfies the list condition.
        If every set $S$ admissible for $5$ in $U$ satisfies $\omega(S)>(1-5\eta/4)w$, retain $U$ and stop there.
        Otherwise choose a set $R_U$ admissible for $5$ in $U$ with $\omega(R_U)\le(1-5\eta/4)w$.
        Set $R_U$ aside and take the components of $H[U\setminus R_U]$ as children.
        Each child is a module of $H[U\setminus R_U]$, but a vertex of $R_U$ may be mixed on it.
        Nevertheless, no vertex of $R_U$ starts an induced $P_4$ into $U\setminus R_U$, by admissibility for $5$.
        Since every strict descendant $W$ of $U$ lies in one of these components, each vertex of $R_U$ meeting $W$ belongs to $B_4(W)$.

        Now suppose that $U$ fails the list condition.
        If the complement of $H[U]$ is disconnected, let $V_1,\ldots,V_f$ be its components and write $a_i=\omega(V_i)$, measured in $H$.
        These sets are pairwise complete in $H$, so $\sum_i a_i=\omega(U)\le w$.
        If every $a_i\le\beta w$, discard $U$ and stop there, since $\chi(U)\le T\sum_i(a_i/w)^D\le\beta^{D-1}T$.
        Otherwise exactly one $V_i$ has $a_i>\beta w$, as $2\beta>1$.
        Make this $V_i$ the only child and set aside $L_U=U\setminus V_i$.
        The set $L_U$ is complete to $V_i$, so $V_i$ is a module of $H[U]$ and $\omega(L_U)\le(1-\beta)w$.

        It remains to process a node $U$ failing the list condition for which both $H[U]$ and its complement are connected.
        Since $\omega(U)>\beta w>1$, Lemma~\ref{lem:modules} gives a partition of $U$ into maximal proper strong modules of $H[U]$ such that every proper module of $H[U]$ lies in a part.
        Distinct parts are complete or anticomplete to each other.
        For each part $V$ put $a_V=\omega(V)$.
        Take all parts with $a_V>\beta w$ as children.
        These parts are pairwise anticomplete since two complete parts of this size would give a clique larger than $w$.

        Choose a list $S_1,\ldots,S_k$ of sets admissible for $4$ in $U$ witnessing failure of the list condition at $U$.
        For each part $V$ put $I_V=\{i\in[k]:V\not\subseteq S_i\}$, using the list chosen at this node.
        If two parts are complete to each other, their index sets are disjoint.
        Otherwise, for a common index $i$ we could choose adjacent vertices outside $S_i$, one in each part.
        Their component in $H[U\setminus S_i]$ is a proper module by admissibility for $4$ and the fact that $S_i\ne\emptyset$.
        Such a module cannot intersect two parts.

        Of the parts with $a_V\le\beta w$, put those with $|I_V|<\eta a_V/2$ together in $L_U$ and reserve each part with $|I_V|\ge\eta a_V/2$ for a separate coloring.
        Both $L_U$ and the reserved parts are disjoint from every child of $U$.
        To see that $\omega(L_U)\le(1-\eta/2)w$, let $J$ be a nonempty clique in $L_U$.
        The parts intersecting $J$ are pairwise complete, so their clique numbers sum to at most $w$.
        The union of their index sets therefore has size less than $\eta w/2\le k/2$.
        For every index $i$ outside this union, $S_i$ contains all the parts intersecting $J$.
        Thus $J$ lies in more than $k/2$ entries of the list, and the choice of the list gives $|J|\le(1-\eta/2)w$.

        \emph{Contacts of a retained node.}
        Every descent is strict, so the construction terminates.
        The retained nodes, the discarded nodes, the sets $R_U$ and $L_U$, and the individually reserved parts partition $A$, omitting empty sets.
        Incomparable nodes are disjoint and anticomplete because they lie in distinct children of a common ancestor.

        Let $X$ be a retained node and let $v\in A\setminus X$ meet $X$.
        On the route from $A$ to $X$, consider the unique step from a node $U$ containing $v$ to a child $V$ not containing $v$.
        If the step sets aside $R_U$, then $v\in R_U$ since every sibling of $V$ is anticomplete to $X$.
        In this case $v\in B_4(X)$ by admissibility for $5$.
        At every other type of step, $V$ is a module of $H[U]$.
        Since $v\in U\setminus V$ meets $X\subseteq V$, it is complete to $V$ and hence to $X$, again giving $v\in B_4(X)$.

        \emph{Coloring the vertices outside the retained nodes.}
        The discarded nodes are pairwise anticomplete, and each has chromatic number at most $\beta^{D-1}T$ by the two rules for discarding nodes.
        They can therefore be colored together with at most $\beta^{D-1}T$ colors.
        We next bound the clique numbers of $\bigcup_U R_U$ and $\bigcup_U L_U$, interpreting $R_U$ or $L_U$ as empty whenever it was not defined.

        In a nonempty clique $J\subseteq\bigcup_U R_U$, the nodes $U$ with $J\cap R_U\ne\emptyset$ form a chain since incomparable nodes are anticomplete.
        Let $W$ be the deepest node on this chain.
        Every vertex of $J\setminus R_W$ comes from a strict ancestor of $W$ and meets $W$ because it sees every vertex of $J\cap R_W$.
        These vertices therefore belong to $B_4(W)\cap Y$.
        Since $R_W\ne\emptyset$, the node $W$ satisfies the list condition, and hence $\omega(B_4(W)\cap Y)<\eta w$.
        Together with $\omega(R_W)\le(1-5\eta/4)w$ this gives $|J|\le\beta w$.

        For a nonempty clique $J\subseteq\bigcup_U L_U$, let $W$ be the deepest node with $J\cap L_W\ne\emptyset$.
        Each vertex $v\in J\setminus L_W$ lies in $L_U$ for some strict ancestor $U$ of $W$.
        The child of $U$ containing $W$ is a module of $H[U]$, and $v$ has a neighbor in this child since it sees every vertex of $J\cap L_W$.
        Thus $J\setminus L_W$ is complete to $W$, giving $|J\setminus L_W|\le w-\omega(W)\le(1-\beta)w$.
        Since $\omega(L_W)\le(1-\eta/2)w$ in either case defining $L_W$, we again have $|J|\le\beta w$.
        The two unions together cost at most $2\beta^DT$ colors by the hypothesis on subsets of $Y$.

        It remains to color the reserved parts.
        We use the first coordinate of a palette to separate adjacent parts at the same node and the second coordinate to separate adjacent parts at different depths.
        Take $kw$ disjoint palettes indexed by $[k]\times[w]$, each of size $\lceil 2\beta^{D-2}T/(\eta w^2)\rceil$.
        For a reserved part $V$ at $U$, use the palettes $(i,h)$ with $i\in I_V$ and $\omega(U)-a_V<h\le\omega(U)$.
        There are $|I_V|a_V\ge\eta a_V^2/2$ available palettes, enough since $\chi(V)\le T(a_V/w)^D\le\beta^{D-2}Ta_V^2/w^2$.

        At the same node, parts joined by an edge have disjoint index sets $I_V$.
        Suppose a part $V$ reserved at $U$ has an edge to a part reserved at a strict descendant $W$.
        Let $V'$ be the child of $U$ containing $W$.
        The sets $V,V'$ are distinct parts of the same partition of $U$ into strong modules, so the edge makes $V$ complete to $V'$.
        Hence $\omega(W)\le\omega(V')\le\omega(U)-a_V$, even if $W$ itself is not a module of $H[U]$.
        Every second coordinate available at $W$ is therefore smaller than every second coordinate used for $V$.
        Parts at incomparable nodes are anticomplete and may reuse colors.
        Since $k\le w$ and $\beta^{D-2}T/w^2\ge(\beta w)^{D-2}\ge1$, the palettes together cost at most $(4/\eta)\beta^{D-2}T$ colors.

        The total cost outside the retained nodes is at most $\beta^{D-1}T+2\beta^DT+(4/\eta)\beta^{D-2}T\le E$.
        Since $\chi(A)>E$ and the retained nodes are pairwise anticomplete, some retained node $X$ has $\chi(X)\ge\chi(A)-E>0$.
        By the retention rule, $X$ is connected, satisfies the list condition and has $\omega(S)>(1-5\eta/4)w$ for every $S$ admissible for $5$ in $X$.
        This applies to $S=N_H(v)\cap X$ for every $v\in B_5(X)$.
        We have already shown that $N_{H[A]}(X)\subseteq B_4(X)$.
    \end{proof}

\section{Separating one member of an anticomplete family}\label{sec:pt-row}

    Let $t\ge7$ be an integer and let $H$ be a finite $P_t$-free graph.
    For a nonempty set $X\subseteq V(H)$, a vertex $x$ outside $X$ is \emph{deep on $X$} if it starts an induced $P_{t-3}$ into $X$.
    Extending the notation of Section~\ref{sec:pt-single}, let $B_{t-3}(X)$ consist of the vertices in $N_H(X)$ that are not deep on $X$.

    \begin{lemma}\label{lem:pt-row}
        Let $X_1,\ldots,X_n$ be pairwise disjoint, pairwise anticomplete nonempty connected sets in $H$, where $n\ge1$.
        For each $i\in[n]$, let $D_i$ be any set of vertices outside $\bigcup_{h=1}^n X_h$ that are deep on $X_i$ and meet at least one $X_j$ with $j\ne i$.
        There are $i\in[n]$ and $F\subseteq[n]\setminus\{i\}$ with $|F|\le4$ such that every vertex of $D_i$ meets $X_j$ for some $j\in F$.
        In particular, $D_i\subseteq\bigcup_{j\in F} B_{t-3}(X_j)$.
    \end{lemma}
    \begin{proof}
        If $x$ is deep on $X_i$, there is no induced path $x$-$a$-$b$-$c$ with $a,b,c$ outside $X_i$ and anticomplete to $X_i$.
        Indeed, joining this path to an induced $P_{t-3}$ from $x$ into $X_i$ would give an induced path on $(t-3)+3=t$ vertices.

        No vertex is deep on two distinct members of the family.
        The two witnessing paths would share only their initial vertex, and their remaining vertices would lie in anticomplete sets.
        Their union would thus induce a path on $2(t-3)-1\ge t$ vertices.
        Hence the sets $D_i$ are disjoint, and a vertex of $D_i$ meeting $X_j$ with $j\ne i$ belongs to $B_{t-3}(X_j)$.
        For $x\in D_i$ put $S(x)=\{j\in[n]\setminus\{i\}:x\text{ meets }X_j\}$.
        Each $S(x)$ is nonempty.
        We seek an index $i$ for which some set of at most four indices intersects every $S(x)$ with $x\in D_i$.

        We make two observations about the adjacency of $x\in D_i$ and $y\in D_j$, where $i\ne j$.
        First, if $j\notin S(x)$ and $i\notin S(y)$, then $xy\notin E(H)$.
        Otherwise joining the witnessing paths by $xy$ gives an induced path on $2(t-3)\ge t$ vertices, since $x$ misses $X_j$, $y$ misses $X_i$ and the two sets are anticomplete.

        Second, suppose that
        \[
            j\in S(x),\qquad i\notin S(y),\qquad S(y)\setminus S(x)\ne\emptyset.
        \]
        We claim that $xy\in E(H)$.
        Choose $k\in S(y)\setminus S(x)$, so $k\ne i,j$.
        Suppose that $xy\notin E(H)$ and put $R=X_j\cup\{y\}\cup X_k$.
        The set $R$ is connected since $y$ meets both $X_j$ and $X_k$, and it is anticomplete to $X_i$.
        Let $C$ be the component of $H[R\setminus N_H(x)]$ containing $y$.
        Since $x$ misses $X_k$ and $y$ meets the connected set $X_k$, we have $\{y\}\cup X_k\subseteq C$.
        Thus $R\setminus C\subseteq X_j$, and $R\setminus C$ is nonempty since $x$ meets $X_j$.
        By connectivity of $R$, some $a\in R\setminus C$ has a neighbor in $C$.
        If $x$ missed $a$, this edge would put $a$ in the same component of $H[R\setminus N_H(x)]$ as $y$.
        Hence $a\in X_j\cap N_H(x)$.
        In particular, $a$ misses $X_k\subseteq C$.
        As $a$ is mixed on $C$, there is an edge $bc$ of $H[C]$ with $ab\in E(H)$ and $ac\notin E(H)$.
        Now $x$-$a$-$b$-$c$ is induced since $x$ misses $C$.
        Since $R$ is anticomplete to $X_i$, joining this path to the path witnessing the depth of $x$ on $X_i$ gives an induced $P_t$, a contradiction.


        \emph{Choosing a pair.}
        Suppose the assertion of the lemma fails.
        Then for every $s\in[n]$ and every $A\subseteq[n]\setminus\{s\}$ with $|A|\le4$, some $d\in D_s$ satisfies $S(d)\cap A=\emptyset$.
        In particular, all the $D_s$ are nonempty.

        Consider ordered pairs $(x,y)$ with $x\in D_i$, $y\in D_j$ and $i\ne j$ satisfying the three displayed conditions of the second observation.
        To see that such a pair exists, choose $x_0\in D_{i_0}$ minimizing $|S(x_0)|$ over $\bigcup_s D_s$.
        Choose $j_0\in S(x_0)$ and use the failure of the lemma with $s=j_0$ and $A=\{i_0\}$ to find $y_0\in D_{j_0}$ missing $X_{i_0}$.
        Since $j_0\in S(x_0)\setminus S(y_0)$ and $|S(y_0)|\ge|S(x_0)|$, we have $S(y_0)\setminus S(x_0)\ne\emptyset$.

        Now minimize $|S(x)\cup S(y)|$ over all pairs satisfying the three conditions, allowing both vertices and both indices to vary.
        Fix a minimizing pair $(x,y)$, its indices $i,j$ and the set $U=S(x)\cup S(y)$.
        In particular $j\in U$ and $xy\in E(H)$ by the second observation.
        No pair satisfying the three conditions can have the union of its index sets contained in $U\setminus\{j\}$.

        \emph{Restricting the possible indices.}
        For every $k\in S(y)\setminus S(x)$ and every $z\in D_k$ missing $X_i$ and $X_j$, we claim that $S(z)\subseteq S(y)$.
        The first observation gives $xz\notin E(H)$, since $x$ misses $X_k$ and $z$ misses $X_i$.
        If $\ell\in S(z)\setminus U$, then the second observation applied to $(y,z)$ gives $yz\in E(H)$, as $k\in S(y)$, $j\notin S(z)$ and $\ell\notin S(y)$.
        Take a neighbor $v$ of $z$ in $X_\ell$.
        Since $x,y$ miss $X_\ell$, the path $x$-$y$-$z$-$v$ is induced.
        Moreover, $y,z$ miss $X_i$ and $\ell\ne i$ since $z$ misses $X_i$.
        This contradicts the depth of $x$ on $X_i$, so $S(z)\subseteq U$.
        If $S(z)\setminus S(y)\ne\emptyset$, the pair $(y,z)$ satisfies the three conditions and $S(y)\cup S(z)\subseteq U\setminus\{j\}$, contrary to minimality.
        This proves the claim.

        Fix $k\in S(y)\setminus S(x)$.
        Since $k\ne i,j$, the failure of the lemma with $s=k$ and $A=\{i,j\}$ gives a vertex $z\in D_k$ missing $X_i$ and $X_j$.
        Fix this $z$, for which the claim gives $S(z)\subseteq S(y)$.
        We next show that for every $h\in S(z)$ and every $a\in D_h$ missing $X_i,X_j,X_k$, we have $S(a)\subseteq U$.
        If $h\notin S(x)$, then $h\in S(y)\setminus S(x)$ by the claim, so the claim with $h$ in place of $k$ and $a$ in place of $z$ gives $S(a)\subseteq S(y)$.
        Suppose that $h\in S(x)$ and $S(a)\setminus U\ne\emptyset$.
        Since $h\in S(z)\cap S(x)$, $i,k\notin S(a)$ and $S(z)\cup S(x)\subseteq U$, the second observation applied to $(z,a)$ and $(x,a)$ gives $za,xa\in E(H)$.
        Take a neighbor $v$ of $x$ in $X_j$.
        Both $z$ and $a$ miss $X_j$, and $xz\notin E(H)$ by the first observation.
        Hence $z$-$a$-$x$-$v$ is induced.
        Since $a,x$ miss $X_k$ and $X_j$ is anticomplete to $X_k$, this path contradicts the depth of $z$ on $X_k$.

        \emph{The final choice.}
        With $z$ still fixed, choose $d\in D_s$ minimizing $|S(d)|$ over all vertices in $\bigcup_{r\in[n]}D_r$ whose index sets are contained in $S(z)$.
        The vertex $z$ itself is a candidate, and the minimization allows $s$ to range over all of $[n]$.
        Take $h\in S(d)$.
        Since $S(d)\subseteq S(z)$, we have $h\notin\{i,j,k\}$, and $h\ne s$ by the definition of $S(d)$.
        Applying the failure of the lemma to $D_h$ with $A=\{i,j,k,s\}$ gives $a\in D_h$ missing $X_i,X_j,X_k,X_s$.
        Since $h\in S(z)$ and $a$ misses $X_i,X_j,X_k$, the preceding paragraph gives $S(a)\subseteq U$.
        Neither $S(d)$ nor $S(a)$ contains $j$, so $S(d)\cup S(a)\subseteq U\setminus\{j\}$.
        If $S(a)\setminus S(d)\ne\emptyset$, then $(d,a)$ contradicts the minimality of $|U|$, since $h\in S(d)$ and $s\notin S(a)$.
        Thus $S(a)\subseteq S(d)$.
        But $h\notin S(a)$, so $S(a)$ is a proper subset of $S(d)$ and is contained in $S(z)$, contradicting the choice of $d$.
    \end{proof}

    \begin{lemma}\label{lem:pt-isolate}
        Let $X_1,\ldots,X_n$ be pairwise disjoint, pairwise anticomplete nonempty connected sets in $H$, where $n\ge1$.
        There are $i\in[n]$, a set $I\subseteq[n]$ with $i\in I$ and $|I|\le5$, and a connected set $M$ containing $X_i$ and disjoint from and anticomplete to every $X_j$ with $j\ne i$, such that
        \[
            N_H(M)\subseteq\bigcup_{j\in I} B_{t-3}(X_j).
        \]
    \end{lemma}
    \begin{proof}
        Write $(Y_1,\ldots,Y_n)$ for the current family, initially $(X_1,\ldots,X_n)$.
        If some vertex $v$ outside $\bigcup_jY_j$ is deep on $Y_i$ and misses every $Y_j$ with $j\ne i$, form the next family by putting $Y_i'=Y_i\cup\{v\}$ and $Y_j'=Y_j$ for $j\ne i$.
        Since $v$ meets $Y_i$ and misses the other sets, the new sets are connected, pairwise disjoint and pairwise anticomplete.

        We claim that $B_{t-3}(Y_i')\subseteq B_{t-3}(Y_i)$.
        Let $x\in B_{t-3}(Y_i')$.
        If $x$ misses $Y_i$, then $x$ sees $v$.
        Prepending $x$ to an induced $P_{t-3}$ from $v$ into $Y_i$ gives an induced path on $t-2$ vertices, since $x$ misses $Y_i$.
        Its first $t-3$ vertices show that $x$ is deep on $Y_i'$, a contradiction.
        Thus $x$ meets $Y_i$, and it cannot be deep on $Y_i$ because a witnessing path into $Y_i$ would still be one into $Y_i'$.
        Replacing each $Y_j$ by $Y_j'$ therefore preserves both $X_j\subseteq Y_j$ and $B_{t-3}(Y_j)\subseteq B_{t-3}(X_j)$.

        Each step increases $\sum_j|Y_j|$, so the process terminates.
        For each member $Y_j$ of the final family, let $D_j$ consist of all vertices outside $Y_j$ deep on $Y_j$.
        Every vertex of $D_j$ meets $Y_j$ and hence lies outside $\bigcup_hY_h$ by pairwise anticompleteness.
        By the stopping rule it also meets some $Y_h$ with $h\ne j$.
        Apply Lemma~\ref{lem:pt-row} to this final family and the sets $D_j$.
        We obtain $i$ and $F\subseteq[n]\setminus\{i\}$ with $|F|\le4$ and $D_i\subseteq\bigcup_{j\in F}B_{t-3}(Y_j)$.

        Take $M=Y_i$ and $I=F\cup\{i\}$, so $|I|\le5$.
        The set $M$ is connected and contains $X_i$, and it is disjoint from and anticomplete to each $X_j\subseteq Y_j$ with $j\ne i$.
        Splitting the external neighbors of $M$ according to whether they are deep on $Y_i$ gives
        \[
            N_H(M)=B_{t-3}(Y_i)\cup D_i
            \subseteq\bigcup_{j\in I} B_{t-3}(Y_j)
            \subseteq\bigcup_{j\in I} B_{t-3}(X_j),
        \]
        as required.
    \end{proof}

\section{Two parameters for covers}\label{sec:covers}

    Let $Y$ be a nonempty vertex set in a graph $G$.

    \emph{Ordered covers.}
    An \emph{ordered cover} of $Y$ in $G$ is a sequence $Q_1,\ldots,Q_s$ of pairwise disjoint, pairwise anticomplete connected sets in $V(G)\setminus Y$.
    Each $y\in Y$ must meet some member of the sequence and be complete to the first member it meets.
    For nonempty $Q\subseteq V(G)$ and $Z\subseteq V(G)$, let $H_Q(Z)$ be the set of vertices of $Z\setminus Q$ complete to $Q$.
    The cost of the ordered cover is $\max_j\omega(H_{Q_j}(Y))$.
    Write $q_G(Y)$ for the minimum of $\omega(Y)$ and the costs of all ordered covers of $Y$ in $G$.

    \emph{Mixed covers.}
    A \emph{mixed cover} of $Y$ in $G$ is a sequence $R_1,\ldots,R_m$ of connected sets in $G$ satisfying the following conditions.
    For $i<j$, either $R_i\subsetneq R_j$ or $R_i$ and $R_j$ are disjoint and anticomplete.
    For every $y\in Y$ there is an index $i=i(y)$ such that
    \begin{enumerate}
        \item $y$ is outside and anticomplete to $R_j$ for every $j<i$, and
        \item $y$ is outside $R_i$, is mixed on $R_i$ and belongs to $B_4(R_i)$.
    \end{enumerate}
    We say that $y$ is \emph{assigned} to $R_{i(y)}$, the first member it meets.
    A later member may contain $y$.
    The cost of a mixed cover is $\max_j\omega(N_G(R_j)\cap Y)$.
    Write $p_G(Y)$ for the minimum of $\omega(Y)$ and the costs of all mixed covers of $Y$ in $G$.

    Both parameters are positive integers at most $\omega(Y)$.
    If a cover of the required type does not exist, the corresponding parameter equals $\omega(Y)$.
    For every nonempty $Z\subseteq Y$ we have $q_G(Z)\le q_G(Y)$ and $p_G(Z)\le p_G(Y)$.
    Indeed, every cover of $Y$ is a cover of $Z$ in the same graph $G$.
    For each member the set on which we compute its cost is intersected with $Z$, so the cost cannot increase.

    \begin{lemma}\label{lem:chain}
        In a mixed cover of cost $p$, the vertices assigned to the members of any inclusion chain have clique number at most $p$.
    \end{lemma}
    \begin{proof}
        Let $K$ be a nonempty clique of vertices assigned to members of the chain.
        Choose $z\in K$ for which $j=i(z)$ is largest.
        We show that $K\subseteq N_G(R_j)\cap Y$.
        The cost at $R_j$ counts every external neighbor in $Y$, including those assigned to earlier members.
        Each vertex of $K$ assigned to $R_j$ belongs to $N_G(R_j)\cap Y$ by definition.


        Let $x\in K$ be assigned to $R_i$ with $i<j$.
        Since the two members belong to the chain, $R_i\subsetneq R_j$.
        If $x\in R_j$, then, as $R_i$ is connected and $x$ is mixed on $R_i$, there is an edge $ab$ in $R_i$ with $xa\in E(G)$ and $xb\notin E(G)$.
        Now $z$ misses $R_i$ and sees $x$, so $z$-$x$-$a$-$b$ is an induced $P_4$ from $z$ into $R_j$, contrary to $z\in B_4(R_j)$.
        Hence $x$ is outside $R_j$ and meets $R_j$ because it meets $R_i$.
        This proves the inclusion and gives $|K|\le p$.
    \end{proof}

    \begin{theorem}\label{th:strong}
        Let $D$ and $\ell$ be as in the introduction.
        For every $P_7$-free graph $G$ and every nonempty $Y\subseteq V(G)$, we have $\chi(Y)\le\omega(Y)^D p_G(Y)^\ell q_G(Y)^\ell$.
    \end{theorem}

\section{A module with many common neighbors on cliques}\label{sec:robust}

    \begin{lemma}\label{lem:robust}
        Let $G$ be a graph, let $Y\subseteq V(G)$ and put $w=\omega(Y)\ge128$, $T=\chi(Y)$ and $q=q_G(Y)$.
        Let $b\ge10$, $D=10^6 b$, $\ell=1000b$ and $\varepsilon=1000^{-3b}$.
        Suppose that for every nonempty $Z\subseteq Y$ we have
        \[
            \chi(Z)\le T\left(\frac{\omega(Z)}w\right)^D
                          \left(\frac{q_G(Z)}q\right)^\ell.
        \]
        Let $M\subseteq V(G)$ and $A\subseteq M\cap Y$ satisfy $\chi(A)\ge1000^{-2b}T/2$.
        If $q\le w/2$, suppose in addition that $Y$ has an ordered cover $Q_1,\ldots,Q_s$ of cost $q$ in $G$ with the following property.
        For every module $U$ of $G[M]$ with $\chi(A\cap U)\ge\varepsilon T$, there is an index $j$ such that $Q_j\subseteq U$ and some vertex of $Y\cap U$ is complete to $Q_j$.

        Then there is a connected module $C$ of $G[M]$ with $\chi(A\cap C)\ge\varepsilon T$ satisfying the following condition.
        For every list $S_1,\ldots,S_{4w}$ of nonempty sets admissible for $4$ in $C$, with repetitions allowed, there exists $Z\subseteq A\cap C$ with $\chi(Z)\ge\varepsilon T$ such that $|\{i\in[4w]:K\subseteq S_i\}|>3w$ for every clique $K$ of $G[Z]$.
    \end{lemma}

    \begin{proof}
        Suppose that no such module $C$ exists.
        For each connected module $U$ of $G[M]$ with $\chi(A\cap U)\ge\varepsilon T$, we can then choose a list of $4w$ sets admissible for $4$ in $U$ such that every $Z\subseteq A\cap U$ with $\chi(Z)\ge\varepsilon T$ contains a clique lying in at most $3w$ entries.
        We shall use these lists to color $A$ with fewer than $1000^{-2b}T/2$ colors.

        Put $a(U)=\omega(A\cap U)$ for $U\subseteq M$ and $\beta=3/4$.
        Since $q_G(Z)\le q$ for every nonempty $Z\subseteq Y$, the hypothesis gives $\chi(Z)\le T(\omega(Z)/w)^D$ for all $Z\subseteq Y$.
        Taking a singleton gives $T\ge w^D$.
        We shall use $\beta^{D-2}\le\varepsilon$, which follows from $D-2\ge1000b$ and $(3/4)^{1000}<1000^{-3}$.

        \emph{Construction of the tree.}
        Start with $M$ as the root.
        At each node $U$ we pass to the children the vertices of $A$ that they contain and set aside the rest of $A\cap U$ for coloring at $U$.
        We keep each child in full, including its vertices outside $A$.
        The children will be pairwise disjoint, pairwise anticomplete proper modules of $G[U]$.
        Thus all nodes are modules of $G[M]$, since every vertex of $M\setminus U$ complete or anticomplete to $U$ has the same relation to each child.
        Incomparable nodes are disjoint and anticomplete.

        If $\chi(A\cap U)<\varepsilon T$ or $a(U)\le\beta w$, discard $U$ and give it no children.
        In either case $\chi(A\cap U)\le\varepsilon T$, since $a(U)\le\beta w$ implies $\chi(A\cap U)\le\beta^D T$.
        For the remaining cases at $U$ we have $\chi(A\cap U)\ge\varepsilon T$ and $a(U)>\beta w$.
        If $G[U]$ is disconnected, its components are the children of $U$ and together cover $U$.

        Suppose next that $G[U]$ is connected and its complement is disconnected.
        Let the parts $V$ be the vertex sets of the components of the complement.
        They are pairwise complete in $G$, so $\sum_V a(V)=a(U)\le w$.
        If every part satisfies $a(V)\le\beta w$, discard $U$ as above, since
        \[
            \chi(A\cap U)\le T\sum_V(a(V)/w)^D
            \le T\beta^{D-1}\sum_V a(V)/w\le\varepsilon T.
        \]
        Otherwise there is a unique part $V$ with $a(V)>\beta w$, since $2\beta>1$.
        Take $V$ as the only child and put aside $J_U=A\cap(U\setminus V)$.
        Every vertex of $J_U$ is complete to $V$.

        It remains to process a node $U$ for which both $G[U]$ and its complement are connected.
        Here $a(U)>\beta w>1$, so Lemma~\ref{lem:modules} gives a partition of $U$ into maximal proper strong modules of $G[U]$ such that every proper module of $G[U]$ lies in one part.
        Distinct parts are complete or anticomplete to each other.
        Take as children precisely the parts $V$ with $a(V)>\beta w$.
        Two such parts cannot be complete to each other, since their intersections with $A$ would together contain a clique of size greater than $2\beta w>w$.

        The vertices of $A\cap U$ outside the children lie in the parts $V$ with $0<a(V)\le\beta w$.
        Since $U$ is connected and $\chi(A\cap U)\ge\varepsilon T$, fix a list $S_1,\ldots,S_{4w}$ witnessing the failure of the conclusion at $U$.
        We choose this list separately at each such node.
        For each part $V$ of $U$ put $I_V=\{i\in[4w]:V\not\subseteq S_i\}$.
        If two parts are complete to each other, their index sets are disjoint.
        Indeed, a common index $i$ would give adjacent vertices in different parts, both outside $S_i$.
        Let $P$ be the component of $G[U\setminus S_i]$ containing them.
        Any vertex mixed on $P$ in $G[U]$ would lie in $S_i$ and, together with an edge of $P$ crossing its neighborhood, would contradict admissibility for $4$.
        Thus $P$ is a module of $G[U]$.
        Since $S_i\ne\emptyset$, this module is proper and must lie in one part, a contradiction.

        Among the parts with $0<a(V)\le\beta w$, put $A\cap V$ in $L_U$ if $|I_V|<a(V)$ and reserve $A\cap V$ for a separate coloring if $|I_V|\ge a(V)$.
        Thus $L_U$ is the union of the intersections in the first class, possibly empty.
        For a nonempty clique $K\subseteq L_U$, the parts $V$ intersecting $K$ are pairwise complete, so their values $a(V)$ sum to at most $w$.
        If $K\not\subseteq S_i$, then $i\in I_V$ for at least one of these parts.
        The number of entries failing to contain $K$ is therefore at most $\sum_V |I_V|<\sum_V a(V)\le w$, where both sums are over the parts intersecting $K$.
        Thus every clique in $L_U$ lies in more than $3w$ entries.
        If $\chi(L_U)\ge\varepsilon T$, taking $Z=L_U$ would contradict the choice of the list at $U$.
        Hence $\chi(L_U)<\varepsilon T$.

        Every child is a proper subset of its parent, so the construction terminates.
        Each vertex of $A$ belongs to a unique deepest node $U$ and is set aside there.
        Thus the sets $A\cap U$ for discarded nodes $U$, the sets $J_U$, the reserved sets $A\cap V$ and the sets $L_U$ partition $A$.
        Each set put aside at $U$ is disjoint from all strict descendants of $U$.

        \emph{Coloring the discarded nodes and the sets $J_U$.}
        The discarded nodes are pairwise incomparable and hence anticomplete, so their intersections with $A$ together require at most $\varepsilon T$ colors.
        For a nonempty clique $K\subseteq\bigcup_U J_U$, the nodes $U$ with $K\cap J_U\ne\emptyset$ form a chain.
        Let $W$ be the deepest such node and $V$ its only child.
        Each vertex of $K\cap J_W$ is complete to $V$, and each vertex of $K\setminus J_W$ is complete to $W$ because it lies in $J_U$ for a strict ancestor $U$ whose only child contains $W$.
        Adjoining $K$ to a maximum clique in $A\cap V$ gives $|K|+a(V)\le w$.
        Since $a(V)>\beta w$, it follows that $\chi(\bigcup_U J_U)\le(1-\beta)^D T$.

        \emph{Coloring the reserved sets.}
        Use a single family of $4w^2$ pairwise disjoint palettes indexed by $[4w]\times[w]$ for the entire tree, each containing $\lceil\beta^{D-2}T/w^2\rceil$ colors.
        For $A\cap V$ reserved at $U$, use the palettes $(i,h)$ with $i\in I_V$ and $a(U)-a(V)<h\le a(U)$.
        There are $|I_V|a(V)\ge a(V)^2$ such palettes, enough to color $A\cap V$ since
        \[
            \chi(A\cap V)\le T(a(V)/w)^D\le\beta^{D-2}Ta(V)^2/w^2.
        \]
        Two reserved sets joined by an edge at the same node use disjoint first coordinates, since their parts are complete to each other and their index sets refer to the same list.
        Suppose that $A\cap V$ reserved at $U$ has an edge to a set reserved at a strict descendant $U'$.
        The child $W$ of $U$ containing $U'$ and the part $V$ are distinct parts of the partition at $U$.
        The edge forces $V$ to be complete to $W$, so $a(U')\le a(W)\le a(U)-a(V)$.
        Thus every second coordinate available at $U'$ is smaller than every second coordinate used for $A\cap V$, regardless of the lists chosen at $U$ and $U'$.
        Sets reserved at incomparable nodes are anticomplete.
        Since $\beta^{D-2}T/w^2\ge(\beta w)^{D-2}\ge1$, rounding up at most doubles the size of each palette, giving a total of at most $8\beta^{D-2}T$ colors.

        \emph{Coloring the sets $L_U$.}
        Label the nodes $U$ at which $L_U$ was defined, including those with $L_U=\emptyset$.
        If $q>w/2$, put $k(U)=\omega(Y\cap U)$.
        If $q\le w/2$, fix the ordered cover $Q_1,\ldots,Q_s$ of $Y$ in the hypothesis and put $k(U)=\max_{j:\,Q_j\subseteq U}\omega(H_{Q_j}(Y\cap U))$.
        In both cases the label uses all of $Y\cap U$, which may contain vertices outside $A$.
        When $q\le w/2$, the hypothesis applies to $U$ because $\chi(A\cap U)\ge\varepsilon T$, so the maximum exists and is positive.
        It is at most $q$ by the cost of the cover.
        Moreover, every $Q_j$ contained in $U$ is also contained in each ancestor of $U$.
        When $q>w/2$, we have $0<k(U)\le w<2q$.
        Thus in both cases the labels lie in $(0,2q]$ and are nondecreasing under inclusion.

        Group the labeled nodes according to the eight intervals $(hq/4,(h+1)q/4]$ for $h=0,\ldots,7$.
        Fix one class $\mathcal U$ and keep the inclusion order inherited from the tree.
        A node is minimal in $\mathcal U$ if none of its strict descendants belongs to $\mathcal U$, even if the node has children in the original tree.
        For $U\in\mathcal U$, a vertex $x\in L_U$ is \emph{active} if it meets a strict descendant of $U$ in $\mathcal U$, and \emph{inactive} otherwise.
        If $x$ meets such a descendant, it is complete to that descendant because the descendant is a module of $G[M]$ disjoint from $L_U$.
        Inactive vertices from distinct nodes of $\mathcal U$ are nonadjacent.
        Indeed, the nodes must be comparable for an edge to exist, and its end at the ancestor would then be active.
        Since $\chi(L_U)<\varepsilon T$ at each node, all inactive vertices in $\mathcal U$ together require at most $\varepsilon T$ colors.

        Let $L$ be the set of active vertices in $\bigcup_{U\in\mathcal U}L_U$ and suppose that $L\ne\emptyset$.
        We construct a new ordered cover of $L$ in $G$ in both cases for $q$.
        For each minimal node $U$ of $\mathcal U$ choose $s_U\in A\cap U$.
        The singletons $\{s_U\}$ lie in $Y$, whereas the members $Q_j$ used to define the labels when $q\le w/2$ lie outside $Y$.
        The minimal nodes are pairwise disjoint and anticomplete, and each is disjoint from $L$.
        Indeed, $L_U$ at a minimal node $U$ consists of inactive vertices, and $L_W$ for any other $W\in\mathcal U$ is disjoint from $U$ because $W$ is either a strict ancestor of $U$ or incomparable with $U$.
        Every active vertex is complete to a strict descendant in $\mathcal U$, which in turn contains a minimal node of $\mathcal U$.
        Thus each active vertex sees at least one representative, and the singletons in any order form an ordered cover of $L$.

        To bound the cost of this cover, fix a minimal node $U$ of $\mathcal U$ and a nonempty clique $K\subseteq L\cap N_G(s_U)$.
        Each vertex of $K$ belongs to $L_W$ for some strict ancestor $W$ of $U$ in $\mathcal U$, since incomparable nodes are anticomplete.
        As $U$ is a module of $G[M]$, every vertex of $K$ is complete to $U$.
        Among the ancestors $W$ with $K\cap L_W\ne\emptyset$, let $U'$ be the one closest to the root.
        Then $K\subseteq Y\cap(U'\setminus U)$, and we can extend a clique witnessing $k(U)$ by all of $K$.


        If $q>w/2$, adjoining $K$ to a maximum clique of $G[Y\cap U]$ gives $k(U')\ge k(U)+|K|$.
        If $q\le w/2$, choose $Q_j\subseteq U$ attaining the maximum in the definition of $k(U)$.
        A clique of size $k(U)$ in $H_{Q_j}(Y\cap U)$ extends by $K$ to a clique in $H_{Q_j}(Y\cap U')$, since $K$ is complete to all of $U$ and hence to $Q_j$.
        The same $Q_j$ occurs in the maximum defining $k(U')$, so $k(U')\ge k(U)+|K|$ in this case as well.
        Both labels lie in the same interval, so $|K|\le q/4$.
        Hence the singleton cover gives $q_G(L)\le q/4$, and the hypothesis applied to $L$ gives $\chi(L)\le4^{-\ell}T$.

        Each class thus costs at most $\varepsilon T+4^{-\ell}T$ colors for its inactive and active vertices together.
        Using disjoint palettes for the eight classes and adding the earlier bounds yields
        \[
            \chi(A)\le\big(9\varepsilon+(1-\beta)^D+8\beta^{D-2}+8\cdot4^{-\ell}\big)T
            \le26\varepsilon T<1000^{-2b}T/2,
        \]
        since $(1-\beta)^D,\beta^{D-2},4^{-\ell}\le\varepsilon$ and $52<1000^b$.
        This contradicts the assumed lower bound on $\chi(A)$.
    \end{proof}

\section{Choosing a connected set in the extremal graph}\label{sec:counter}

    Suppose that Theorem~\ref{th:strong} fails.
    Return to $b=689d$, $D=10^6b$ and $\ell=1000b$.
    Among the $P_7$-free graphs in which Theorem~\ref{th:strong} fails for some nonempty vertex set, choose a graph $G$ of minimum order.
    In this fixed graph choose a nonempty $Y$ maximizing $\chi(Y)/(\omega(Y)^D p_G(Y)^\ell q_G(Y)^\ell)$.
    Put $T=\chi(Y)$, $w=\omega(Y)$, $p=p_G(Y)$ and $q=q_G(Y)$.
    The maximum exceeds one, so $T>w^D$ and $w\ge2$.
    For every nonempty $Z\subseteq Y$, maximality gives
    \begin{equation}\label{eq:power}
        \chi(Z)\le T\left(\frac{\omega(Z)}{w}\right)^D
                   \left(\frac{p_G(Z)}p\right)^\ell
                   \left(\frac{q_G(Z)}q\right)^\ell .
    \end{equation}
    Each ratio is at most one, since the cover parameters on both sides are computed in $G$.
    If $\emptyset\ne Z\subsetneq Y$, then $G[Z]$ is a $P_7$-free graph with fewer vertices than $G$.
    By minimality, Theorem~\ref{th:strong} holds in $G[Z]$ with $Z$ as the entire vertex set.
    The parameters in that application are $p_{G[Z]}(Z)$ and $q_{G[Z]}(Z)$, each at most $\omega(Z)$.
    This gives $\chi(Z)\le\omega(Z)^{D+2\ell}$, which also holds for $Z=\emptyset$.

    In fact $w>128$.
    The neighborhood bound in Section~\ref{sec:pt-mixed} gives $\chi(J)\le14^{\omega(J)-1}$ for each nonempty $P_7$-free graph $J$ by induction on $\omega(J)$.
    For the induction step, take a neighborhood of chromatic number at least $\chi(J)/14$ and use the fact that its clique number is at most $\omega(J)-1$.
    If $2\le w\le128$, then $T\le14^{127}<2^D\le w^D$, a contradiction.

    Put $\eta=1/128$, $\lambda=1000^{-b}$, $u=\lambda T$ and $\varepsilon=\lambda^3$.
    If $p\le w/3$, fix a mixed cover $R_1,\ldots,R_m$ of $Y$ of cost $p$.
    If $q\le w/2$, fix an ordered cover $Q_1,\ldots,Q_s$ of $Y$ of cost $q$.
    Each cover exists whenever specified, since the corresponding parameter is then strictly less than $w$.
    We keep $G,Y$ and these covers fixed for the rest of the proof.
    We impose no conditions on the intersections of the two covers.

    For $X\subseteq Y$ we compute $N_G(X)$, $B_4(X)$ and $B_5(X)$ in $G$, so these sets may contain vertices outside $Y$.
    Call a connected set $X\subseteq Y$ a \emph{core} if $\chi(X)\ge\lambda u/2$, $X$ satisfies the list condition of Section~\ref{sec:pt-single}, and $\omega(N_G(v)\cap X)>(1-5\eta/4)w$ for every $v\in B_5(X)$.
    The list condition gives $\omega(B_4(X)\cap Y)<\eta w$ and, by taking every entry of the list equal to $X$, also $\omega(X)>(1-\eta/2)w$.
    Moreover, $B_4(X)\subseteq B_5(X)$, since the first four vertices of an induced $P_5$ into $X$ would give an induced $P_4$ into $X$.

    Fix any $B\subseteq Y$ with $\chi(B)\ge u$.
    Apply Lemma~\ref{lem:pair} in the graph $G[Y]$ with $U=B$.
    Its two chromatic bounds follow from~\eqref{eq:power} and the preceding application of minimality.
    Every induced subgraph of $G[Y]$ satisfies the blockade hypothesis by Theorem~\ref{thm:blockades} with $t=7$ and $b=689d$.
    We obtain disjoint anticomplete sets $B',B''\subseteq B$, each of chromatic number at least $\lambda\chi(B)\ge\lambda u$.

    Apply Lemma~\ref{lem:pt-single} separately to $B'$ and $B''$, using $H=G$ and the same set $Y$ in both applications.
    Its chromatic hypothesis follows from~\eqref{eq:power}, and its error satisfies
    \[
        E/T=515(1-1/512)^{D-2}\le515\exp(-(D-2)/512)<\varepsilon/2.
    \]
    The resulting connected sets $X'\subseteq B'$ and $X''\subseteq B''$ are anticomplete.
    Each has chromatic number at least $\lambda u-E>\lambda u/2$ since $\varepsilon T<\lambda u$, and the other conclusions of Lemma~\ref{lem:pt-single} make both sets cores.

    Thus every such $B$ contains at least two disjoint anticomplete cores.
    Among all families of pairwise disjoint, pairwise anticomplete cores in $B$, choose one of maximum cardinality, say $X_1,\ldots,X_n$.
    We do not require this family to contain $X'$ or $X''$.
    Lemma~\ref{lem:pt-isolate} gives an index $i$, a set $I\subseteq[n]$ with $i\in I$ and $|I|\le5$, and a connected set $M$ containing $A:=X_i$.
    Here $A\subseteq B\cap M$, but $M$ is obtained by enlarging $X_i$ in $G$ and may contain vertices outside $Y$.
    The set $M$ is disjoint from and anticomplete to every $X_j$ with $j\ne i$, and $N_G(M)\subseteq\bigcup_{j\in I}B_4(X_j)$, where the sets $X_j$ are the original cores.
    Thus $\omega(N_G(M)\cap Y)\le5\eta w$.
    Every $v\in N_G(M)$ belongs to $B_4(X_j)\subseteq B_5(X_j)$ for some $j\in I$, so $v$ sees a clique of size greater than $(1-5\eta/4)w$ in $X_j\subseteq B$.
    If $\chi(M\cap B)\ge u$, applying the preceding argument to $M\cap B$ in place of $B$ gives two disjoint anticomplete cores inside $M\cap B$.
    Both are disjoint from and anticomplete to each $X_j$ with $j\ne i$, so replacing $X_i$ by these two cores gives a family of size $n+1$ in $B$.
    Hence $\chi(M\cap B)<u$.

    \begin{lemma}\label{lem:insideQ}
        If $q\le w/2$ and $U$ is a module of $G[M]$ with $\chi(A\cap U)\ge\varepsilon T$, then $U$ contains some $Q_j$ and a vertex of $A\cap U$ complete to $Q_j$.
    \end{lemma}
    \begin{proof}
        Since $\chi(A\cap U)\ge\varepsilon T>E$, apply Lemma~\ref{lem:pt-single} with $H=G$, the fixed set $Y$ and $A\cap U$ as the set to be reduced.
        The resulting connected set $X$ lies in $A\cap U=X_i\cap U$ and satisfies $\omega(X)>(1-\eta/2)w$ by the list condition.
        In particular $X$ is anticomplete to every $X_k$ with $k\ne i$.
        We keep the original cores $X_1,\ldots,X_n$ in the bound on $N_G(M)$.
        Since $X\subseteq Y$ is nonempty, the fixed ordered cover of $Y$ has a member with an edge to $X$.
        Let $j$ be the least index of such a member.
        Every vertex of $X$ meeting $Q_j$ misses all earlier members and is therefore complete to $Q_j$.
        It follows that each $r\in Q_j$ meets $X$ and satisfies $N_G(r)\cap X=H_{Q_j}(X)$, a set of clique number at most $q\le w/2$.
        Since $r\notin Y$ and $w/2<(1-5\eta/4)w$, the bound for $B_5(X)$ in Lemma~\ref{lem:pt-single} implies that $r$ starts an induced path $r$-$x_1$-$x_2$-$x_3$-$x_4$ into $X$.

        Fix such a vertex $r$ and suppose that $r$ meets $X_k$ for some $k\ne i$.
        There are two ways in which this path could extend to an induced $P_7$.
        If $r$ is mixed on $X_k$, connectivity gives an edge $az$ of $X_k$ with $ra\notin E(G)$ and $rz\in E(G)$.
        Prepending $a,z$ gives an induced $P_7$ because $X_k$ is anticomplete to $X\subseteq X_i$.
        Thus $r$ is complete to $X_k$.
        If some $z\in X_k$ sees a vertex $s'\in Q_h$ with $h<j$, then $s'$ misses $X$ by minimality of $j$ and misses $Q_j$ by the definition of an ordered cover.
        Prepending $s',z$ now gives an induced $P_7$.

        Consequently no vertex of $X_k$ meets an earlier member, and every vertex of $X_k$ meets $Q_j$ through $r$.
        This makes $X_k$ complete to $Q_j$, contrary to $\omega(X_k)>w/2\ge q$.
        Thus $r$ misses every $X_k$ with $k\ne i$.
        The first four vertices of the path from $r$ into $X$ show that $r\notin B_4(X_i)$.
        Hence $r\notin\bigcup_{k\in I}B_4(X_k)$ and so $r\notin N_G(M)$.
        As $r$ meets $X\subseteq M$, we have $r\in M$.

        If $r\in M\setminus U$, then $r$ is complete to $U$ because $U$ is a module of $G[M]$ and $r$ meets $X\subseteq U$.
        This contradicts $\omega(N_G(r)\cap X)\le w/2<\omega(X)$.
        Thus $Q_j\subseteq U$, and any vertex of $X$ meeting $Q_j$ is the required vertex of $A\cap U$.
    \end{proof}

    We have $\chi(A)\ge\lambda u/2=1000^{-2b}T/2$.
    Dropping the factor $(p_G(Z)/p)^\ell$ in~\eqref{eq:power} gives the chromatic hypothesis of Lemma~\ref{lem:robust}, and Lemma~\ref{lem:insideQ} gives its additional hypothesis when $q\le w/2$.
    Applying Lemma~\ref{lem:robust} to $M$ and $A=X_i$ gives a connected module $C$ of $G[M]$ with the list property of that lemma.
    We have $A\cap C\subseteq B\cap C\subseteq B\cap M$.
    The lower bound $\chi(A\cap C)\ge\varepsilon T$ concerns the intersection with the original core, while $C$ itself may extend outside $B$ or even outside $Y$.
    By~\eqref{eq:power} and $\varepsilon>(1-\eta)^D$, we have $\omega(A\cap C)>(1-\eta)w$.

    The selected module $C$ satisfies
    \begin{equation}\label{eq:piece}
        \begin{aligned}
            \chi(B\cap C)&<u,\qquad \omega(N_G(C)\cap Y)\le6\eta w,\\
            \omega(N_G(v)\cap B)&>(1-5\eta/4)w\qquad\text{for every }v\in N_G(C).
        \end{aligned}
    \end{equation}
    The first bound follows from $C\subseteq M$.
    For the other two, $N_G(C)\setminus M\subseteq N_G(M)$ since $C\subseteq M$.
    Thus the vertices of $N_G(C)\setminus M$ each see a clique of size greater than $(1-5\eta/4)w$ in $B$, and those in $Y$ have clique number at most $5\eta w$.
    Every neighbor in $M\setminus C$ is complete to $C$ by the module property, so it sees a clique of size greater than $(1-\eta)w$ in $A\cap C\subseteq B$.
    Any clique of these latter neighbors in $Y$ can be joined to that clique in $A\cap C$, and hence has size less than $\eta w$.
    Adding the two clique bounds gives~\eqref{eq:piece}.
    Finally, if $q\le w/2$, Lemma~\ref{lem:insideQ} applies to $C$ itself.

\section{External contacts of the selected module}\label{sec:external}

    Keep $B$, the family of cores, $A=X_i$, $M$ and $C$ from Section~\ref{sec:counter}.

    \begin{lemma}\label{lem:crossing}
        Suppose that $p\le w/3$.
        Let $D_C$ consist of the vertices of $A\cap C$ assigned to members $R$ of the fixed mixed cover with $R\not\subseteq C$.
        Then $\chi(D_C)\le 11\cdot3^{-D}T$.
    \end{lemma}
    \begin{proof}
        Let $\mathcal R$ be the subfamily of $R_1,\ldots,R_m$ consisting of the members to which vertices of $D_C$ are assigned.
        We keep each such member in full, with its original assignments.
        We shall cover $\mathcal R$ by at most eleven inclusion chains.

        For each $R\in\mathcal R$ choose $y_R\in D_C$ assigned to $R$.
        Since $y_R\in C$ meets $R$ and $R$ is connected, there is a path from $y_R$ to $R\setminus C$ with all vertices after $y_R$ in $R$.
        The first vertex of this path outside $C$ belongs to $R\cap N_G(C)$.
        This argument also applies when $R$ is disjoint from $C$.

        \emph{Members not contained in $M$.}
        For each $R\in\mathcal R$ with $R\not\subseteq M$, a path from $y_R\in C\subseteq M$ to $R\setminus M$ through $R$ gives a vertex $r_R\in R\cap N_G(M)$.
        By the bound on $N_G(M)$, we may choose one $j\in I$ with $r_R\in B_4(X_j)$.
        For each $j\in I$, let $\mathcal R(X_j)$ consist of the members for which we chose $j$.
        Here $j$ indexes a core $X_j$, independently of the positions of the members in the mixed cover.

        Fix $j\in I$ and suppose that $R,S,U\in\mathcal R(X_j)$ are pairwise incomparable.
        The mixed cover makes them disjoint and pairwise anticomplete.
        Put $k=\lceil\eta w\rceil\ge2$.
        Form a list of $k$ sets from the three neighborhoods $N_G(r_R)\cap X_j$, $N_G(r_S)\cap X_j$ and $N_G(r_U)\cap X_j$, distributing the positions as evenly as possible.
        Each entry is admissible for $4$ in $X_j$.
        Each of the three vertices contributes at most $\lceil k/3\rceil\le k/2$ entries, with multiplicities $1,1,0$ when $k=2$.
        By the list condition on $X_j$, a clique $J\subseteq X_j$ of size greater than $(1-\eta/2)w$ lies in more than $k/2$ entries.
        Thus at least two of the three vertices, say $r_R$ and $r_S$, are complete to $J$.

        Since $r_S\in S$ and $S$ is anticomplete to $R$, no vertex of $J$ belongs to $R$.
        Since $r_R\in R$ is complete to $J$, every vertex of $J$ meets $R$.
        Hence $J\subseteq N_G(R)\cap Y$, contrary to $|J|>w/3\ge p$.
        Thus $\mathcal R(X_j)$ has at most two inclusion-minimal members.
        Every member of $\mathcal R(X_j)$ contains a minimal member of $\mathcal R(X_j)$, and those containing any one minimal member form a chain because they intersect.
        This gives at most $2|I|$ chains.

        \emph{Members contained in $M$ but not in $C$.}
        The members of $\mathcal R$ outside $\bigcup_{j\in I}\mathcal R(X_j)$ are precisely those contained in $M$.
        For each such $R$, the vertex of $R\cap N_G(C)$ found above lies in $M\setminus C$ and is complete to $C$ by the module property.
        If two such members were incomparable, the two corresponding vertices would both be complete to a clique $J$ of size greater than $(1-\eta)w$ in $A\cap C$.
        Anticompleteness of the two members would put $J$ outside both of them, so each would have cost at least $|J|>p$.
        These members therefore form one chain.

        In total we have at most $2|I|+1\le11$ chains.
        For each chain, Lemma~\ref{lem:chain} bounds the clique number of the vertices of $D_C$ assigned to its members by $p\le w/3$.
        By~\eqref{eq:power} those vertices require at most $3^{-D}T$ colors per chain.
        Adding the bounds proves the lemma.
    \end{proof}

    \begin{lemma}\label{lem:half}
        We have $\omega(B_4(C)\cap Y)\le p/2$.
    \end{lemma}
    \begin{proof}
        If $p>w/3$, then $B_4(C)\subseteq N_G(C)$ and~\eqref{eq:piece} gives the bound $6\eta w<w/6<p/2$.
        Suppose that $p\le w/3$ and that $K\subseteq B_4(C)\cap Y$ is a clique of size $k>p/2$.

        \emph{One set for all cliques.}
        Form a list of $4w$ sets by repeating the neighborhoods $N_G(x)\cap C$ for $x\in K$ as evenly as possible.
        These sets are nonempty and admissible for $4$ in $C$.
        Each $x\in K$ contributes at least $\lfloor4w/k\rfloor\ge3w/k$ entries, since $k\le w$.
        The module $C$ chosen in Section~\ref{sec:counter} satisfies the conclusion of Lemma~\ref{lem:robust} for every such list.
        For this particular list we obtain $Z\subseteq A\cap C$ with $\chi(Z)\ge\varepsilon T$ such that for every clique $J_0$ in $Z$ fewer than $w$ entries fail to contain $J_0$.
        Each vertex of $K$ not complete to $J_0$ accounts for at least $3w/k$ such entries.
        Thus fewer than $k/3$ vertices of $K$ fail to be complete to $J_0$, for every clique $J_0$ in this same set $Z$.

        \emph{A member with large cost inside $C$.}
        Put $Z'=Z\setminus D_C$.
        Thus $Z'$ consists exactly of the vertices of $Z$ whose assigned members in the fixed mixed cover of $Y$ are contained in $C$.
        Since every clique of $Z'$ is a clique of $Z$, the bound on the number of vertices of $K$ failing to be complete to a clique still holds in $Z'$.
        By Lemma~\ref{lem:crossing} and $11\cdot3^{-D}<\varepsilon/2$, we have $\chi(Z')\ge\varepsilon T/2$.
        If $p_G(Z')\le15p/16$, then~\eqref{eq:power} gives $\chi(Z')\le(15/16)^\ell T\le\exp(-\ell/16)T<\varepsilon T/2$.
        Hence $p_G(Z')>15p/16$.

        Let $j_1<\cdots<j_a$ be the distinct indices $i(y)$ for $y\in Z'$ in the fixed mixed cover $R_1,\ldots,R_m$ of $Y$.
        Take the subsequence $(R_{j_1},\ldots,R_{j_a})$ without changing any of its members.
        Each lies in $C$, and the inclusion and anticompleteness conditions are inherited from the original sequence.
        A vertex $y\in Z'$ with $i(y)=j_h$ is still outside and anticomplete to all preceding members, and is still mixed on $R_{j_h}$ and in $B_4(R_{j_h})$.
        Thus we have a mixed cover of $Z'$ in $G$ with the same assigned member for each $y\in Z'$.

        At a retained member $R$, the set used to compute its cost has changed from $N_G(R)\cap Y$ to $N_G(R)\cap Z'$.
        The new cover has cost at least $p_G(Z')>15p/16$, so some retained member $R$ admits a clique $J\subseteq N_G(R)\cap Z'$ of size greater than $15p/16$.
        The rule for retaining $R$ also supplies a vertex $y\in Z'$ assigned to $R$.
        We do not assume that $y\in J$ or that the vertices of $J$ are assigned to $R$.

        \emph{Enlarging the clique.}
        Let $K_0$ consist of the vertices of $K$ complete to $J$ and adjacent to $y$.
        Applying the property of $Z$ separately to $J$ and $\{y\}$ excludes fewer than $k/3$ vertices of $K$ each time.
        Thus $|K_0|>k/3$ without any assumption on the edges between $y$ and $J$.

        We show that every $x\in K_0$ meets $R$.
        Since $y$ is mixed on the connected set $R$, there is an edge $ab$ of $R$ with $ya\in E(G)$ and $yb\notin E(G)$.
        If $x$ misses $R$, then $x$-$y$-$a$-$b$ is an induced $P_4$ from $x$ into $C$, since $y\in Z'\subseteq C$ and $a,b\in R\subseteq C$.
        This contradicts $x\in B_4(C)$.


        All vertices of $K_0$ lie outside $C$ and hence outside $R$.
        In particular $K_0$ is disjoint from $J\subseteq Z'\subseteq C$.
        Both sets lie in $N_G(R)\cap Y$, and $K_0$ is complete to $J$.
        Thus $J\cup K_0$ is a clique of size greater than $15p/16+k/3>p$ in the set used to compute the original cost of $R$.
        This contradicts the cost of $R$ in the original mixed cover of $Y$.
    \end{proof}

\section{Coloring the extremal set}\label{sec:finish}

    \begin{proof}[Proof of Theorem~\ref{th:strong}]
        Keep the graph $G$, the extremal set $Y$, the parameters $w,T,p,q$ and the covers fixed in Section~\ref{sec:counter}.
        We repeat the construction of Sections~\ref{sec:counter} and~\ref{sec:external} with successively smaller choices of $B\subseteq Y$.

        \emph{The sets and their bags.}
        Start with $B_1=Y$.
        Whenever $\chi(B_i)\ge u$, carry out the construction with $B=B_i$.
        Write $X^{(i)}$, $M_i$ and $C_i$ for the core $A$, the connected set $M$ and the connected module $C$ of $G[M]$ obtained in this application.
        In particular, $X^{(i)}\subseteq B_i\cap M_i$, $C_i\subseteq M_i$ and $\chi(X^{(i)}\cap C_i)\ge\varepsilon T$.

        Retain $C_i$ in full and call $A_i=B_i\cap C_i$ its \emph{bag}.
        Put $B_{i+1}=B_i\setminus A_i=B_i\setminus C_i$.
        Thus $B_i=Y\setminus\bigcup_{h<i}C_h$, and $A_i$ consists of the vertices of $Y$ that first occur in $C_i$.
        The set $C_i$ may also contain vertices in earlier bags and vertices outside $Y$.
        Since $X^{(i)}\cap C_i\subseteq A_i$, the lower bound above and~\eqref{eq:piece} give $\varepsilon T\le\chi(A_i)<u$.
        Each step removes at least one vertex, so after some $n$ steps the remainder satisfies $\chi(B_{n+1})<u$.
        The bags $A_1,\ldots,A_n$ and $B_{n+1}$ partition $Y$.
        For each $i\in[n]$, the bounds on $N_G(C_i)$ in~\eqref{eq:piece} use $B_i$ in place of $B$, and Lemma~\ref{lem:half} gives $\omega(B_4(C_i)\cap Y)\le p/2$ for the full set $C_i$.

        For $i<j$, we have $B_j\cap C_i=\emptyset$.
        Thus for each $v\in C_i$, the set $N_G(v)\cap B_j$ lies in $N_G(C_i)\cap Y$ and has clique number at most $6\eta w$ by~\eqref{eq:piece} at step $i$.
        If $v\in C_i\setminus C_j$ met $C_j$, then~\eqref{eq:piece} at step $j$ would give $\omega(N_G(v)\cap B_j)>(1-5\eta/4)w>6\eta w$.
        Hence no vertex of $C_i\setminus C_j$ meets $C_j$.
        Since $C_i$ is connected, either $C_i\subseteq C_j$ or $C_i$ and $C_j$ are disjoint and anticomplete.
        In the first case the inclusion is strict, as $A_j$ is nonempty and disjoint from $C_i$.

        Order the sets $C_1,\ldots,C_n$ by inclusion, with larger sets above smaller ones.
        The strict supersets of each $C_i$ form a chain, since they all intersect $C_i$.
        This gives a forest with the maximal sets as roots.
        The parent of each nonroot node is its least strict superset among the $C_i$.
        Each node $C_i$ carries its original bag $A_i$.
        If $C_i$ is a strict descendant of $C_j$, then $i<j$ and $A_j\subseteq B_j$ is disjoint from $C_i$.
        Two incomparable nodes are disjoint and anticomplete.

        \emph{Vertices starting four-vertex paths.}
        Let $D_*$ consist of all $x\in A_j$, over all $j$, that start an induced $P_4$ into at least one strict descendant of $C_j$.
        Put $A_j'=A_j\setminus D_*$ for each $j$.
        We remove vertices only from the bags, leaving the sets $C_j$ and their inclusion order unchanged.
        If $x\in A_j'$ meets any strict descendant $C$ of $C_j$, then $x$ lies outside $C$ and starts no induced $P_4$ into $C$, so $x\in B_4(C)$.
        We need this for every such $C$ because $x$ may contribute to the cost of several members of a mixed cover.

        To bound $\omega(D_*)$, let $J$ be a nonempty clique in $D_*$ and let $i$ be the least index with $J\cap A_i\ne\emptyset$.
        Put $K=J\cap A_i$.
        Every vertex of $J\setminus K$ lies outside $C_i$ and sees a vertex of $K$, so $|J\setminus K|\le6\eta w$ by~\eqref{eq:piece}.
        For each $x\in K$ choose a strict descendant $U_x$ of $C_i$ into which $x$ starts an induced $P_4$.
        The entire bag $A_i$ is disjoint from every $U_x$.

        For distinct $x,y\in K$, either $x$ meets $U_y$ or $y$ meets $U_x$.
        Indeed, if both contacts are absent, neither node contains the other, since $x$ meets $U_x$ and $y$ meets $U_y$.
        Thus $U_x$ and $U_y$ are disjoint and anticomplete.
        The two witnessing paths joined by $xy$ then form an induced path on eight vertices.
        Its first seven vertices induce a $P_7$, a contradiction.

        Count ordered pairs $(x,y)\in K^2$ with $x$ meeting $U_y$.
        All diagonal pairs and at least one orientation of every unordered pair are counted.
        For each fixed $y$, the possible first entries form a clique in $N_G(U_y)\cap Y$, of size at most $6\eta w$ by~\eqref{eq:piece} at the step that produced $U_y$.
        Hence $|K|(|K|+1)/2\le6\eta w|K|$ and $|K|\le12\eta w$.
        Together with the bound on $J\setminus K$, this gives $\omega(D_*)\le18\eta w$ and thus $\chi(D_*)\le(18\eta)^DT$ by~\eqref{eq:power}.

        \emph{Grouping the nodes by their labels.}
        As in the proof of Lemma~\ref{lem:robust}, put $k(C)=\omega(Y\cap C)$ if $q>w/2$.
        If $q\le w/2$, put $k(C)=\max_{j:\,Q_j\subseteq C}\omega(H_{Q_j}(Y\cap C))$.
        In the latter case Lemma~\ref{lem:insideQ} at the step producing $C$ ensures that the maximum exists and is positive, and the cost of the ordered cover bounds it by $q$.
        In either case the labels are nondecreasing under inclusion and lie in $(0,2q]$.

        Partition the nodes according to the eight intervals $(hq/4,(h+1)q/4]$ for $h=0,\ldots,7$.
        Fix one interval and let $\mathcal C$ be the subsequence of $(C_1,\ldots,C_n)$ whose labels lie in that interval.
        We keep the original indices and the inclusion order on these nodes.
        In particular, a node is minimal in $\mathcal C$ if none of its strict descendants lies in $\mathcal C$.
        We color the union of $A_j'$ over $C_j\in\mathcal C$.
        A vertex $x\in A_j'$ is \emph{active} if it meets some strict descendant of $C_j$ in $\mathcal C$, and \emph{inactive} otherwise.
        Inactive vertices from distinct bags in this interval are nonadjacent.
        Indeed, an edge would require the nodes to be comparable, and its end in the ancestor's bag would then be active.
        Since each bag has chromatic number less than $u$, the inactive vertices together require at most $u$ colors.

        For each active vertex $x\in A_j'$ let $C(x)=C_i$ be the strict descendant of $C_j$ in $\mathcal C$ of least index met by $x$.
        Then $i<j$.
        Every node $C_h\in\mathcal C$ with $h<i$ is either a strict descendant of $C_j$ missed by $x$ or incomparable with $C_j$.
        In both cases $x$ is outside and anticomplete to $C_h$.
        Thus $C(x)$ is the first member of $\mathcal C$ met by $x$.
        Since $x$ is outside $C(x)$ and meets it, $x$ is either complete to $C(x)$ or mixed on it.
        Denote the two sets of active vertices by $L$ and $F$, respectively.


        \emph{Complete first contact.}
        Suppose $L\ne\emptyset$.
        For $x\in L$, the node $C(x)$ is inclusion-minimal in $\mathcal C$.
        Otherwise $x$ would also meet a smaller node of $\mathcal C$ contained in $C(x)$, and that node would have smaller index.
        The minimal nodes are disjoint and pairwise anticomplete, and none contains a vertex of $L$.
        Indeed, a minimal node has no active vertex in its bag and has no strict descendant in $\mathcal C$.
        It is disjoint from the bags of its strict ancestors and of all incomparable nodes.
        Passing from $\mathcal C$ to its minimal members in their original order therefore preserves $C(x)$ as the first member met by each $x\in L$.
        Since each node is connected, this subsequence is an ordered cover of $L$ in $G$.

        We use the whole minimal node $C$ as a cover member.
        In Lemma~\ref{lem:robust} a single representative sufficed because every node was a module of the same graph $G[M]$.
        Here the sets $M$ can differ between steps, so a neighbor of a representative need not be complete to $C$.

        Let $J$ be a nonempty clique in $H_C(L)$ for a minimal node $C$.
        Every vertex of $J$ belongs to a bag at a strict ancestor of $C$ in $\mathcal C$.
        These ancestors form a chain, so there is a largest one $C'$ whose bag intersects $J$.
        Then $J\subseteq Y\cap(C'\setminus C)$ and $J$ is complete to $C$.
        If $q>w/2$, adjoin $J$ to a maximum clique in $Y\cap C$.
        If $q\le w/2$, choose $Q_j\subseteq C$ attaining $k(C)$ and adjoin $J$ to a maximum clique in $H_{Q_j}(Y\cap C)$.
        The enlarged clique in the second case is still complete to $Q_j$.
        In both cases $k(C')\ge k(C)+|J|$, so $|J|\le q/4$ by the width of the interval.
        Thus $q_G(L)\le q/4$, and~\eqref{eq:power} gives $\chi(L)\le4^{-\ell}T$.

        \emph{Mixed first contact.}
        Suppose $F\ne\emptyset$.
        For $x\in F$, the node $C(x)$ may have strict descendants in $\mathcal C$.
        The vertex $x$ misses every such descendant because all these descendants precede $C(x)$.
        We keep the whole sequence $\mathcal C$, so it still contains $C(x)$ even when $C(x)$ is not minimal.
        The sequence satisfies the required inclusion and anticompleteness conditions for a mixed cover.
        Every $x\in F$ is outside and anticomplete to the members preceding $C(x)$, is mixed on $C(x)$ and belongs to $B_4(C(x))$ since $x\notin D_*$.
        These conditions assign $x$ to $C(x)$.
        Its own node $C_j$ occurs later and contains $x$, as allowed in a mixed cover.

        To bound the cost of this new cover, fix any $C\in\mathcal C$ and any $x\in N_G(C)\cap F$.
        The node whose bag contains $x$ cannot be contained in $C$, since $x$ lies outside $C$, and cannot be incomparable with $C$, since $x$ meets $C$.
        It is therefore a strict ancestor of $C$.
        As $x\notin D_*$, we have $x\in B_4(C)$ even when $C\ne C(x)$.
        Hence $N_G(C)\cap F\subseteq B_4(C)\cap Y$, and Lemma~\ref{lem:half} at the step producing $C$ gives $\omega(N_G(C)\cap F)\le p/2$.
        Thus $p_G(F)\le p/2$, and~\eqref{eq:power} gives $\chi(F)\le2^{-\ell}T$.

        In each interval the inactive vertices, $L$ and $F$ partition the union of the corresponding sets $A_j'$.
        Over all eight intervals these sets $A_j'$ partition $Y\setminus(D_*\cup B_{n+1})$.
        Using disjoint palettes for the three classes in each interval, for $D_*$ and for $B_{n+1}$ gives
        \[
            T\le(18\eta)^DT+u+8\big(u+4^{-\ell}T+2^{-\ell}T\big)<T,
        \]
        since $\eta=1/128$, $u=1000^{-b}T$, $\ell=1000b$ and $b\ge10$.
        This contradiction proves the theorem.
    \end{proof}

    \begin{proof}[Proof of Theorem~\ref{th:main}]
        For a nonempty graph $G$ take $Y=V(G)$ in Theorem~\ref{th:strong} and use $p_G(Y),q_G(Y)\le\omega(Y)$.
        The empty graph satisfies the same bound.
    \end{proof}

\section*{Use of generative AI} 

    Our starting point was the observation that the argument in the proof of Claim~5.4.2(b) of~\cite{HZZ-color} can be adapted to yield an induced $P_4$ without assuming that the graph is $P_6$-free.
    We shared this observation with ChatGPT-6.3 (OpenAI) and developed the results of this paper through a series of discussions with the model.
    The authors have verified all arguments and take full responsibility for the content of this paper.

\end{document}